\documentclass[12pt]{amsart}
\usepackage{amssymb}
\usepackage{amsfonts}
\usepackage{latexsym}
\usepackage{enumerate}
\usepackage{booktabs}
\usepackage{array}
\usepackage{hyperref}
\allowdisplaybreaks
\makeatletter
\@namedef{subjclassname@2020}{%
  \textup{2020} Mathematics Subject Classification}
\makeatother

\hypersetup{
  colorlinks=true,
  linkcolor=blue,
  citecolor=blue,
  urlcolor=blue
}

\newtheorem{theorem}{Theorem}[section]
\newtheorem{lemma}[theorem]{Lemma}
\newtheorem{proposition}[theorem]{Proposition}
\newtheorem{corollary}[theorem]{Corollary}

\theoremstyle{definition}
\newtheorem{definition}[theorem]{Definition}
\newtheorem{example}[theorem]{Example}
\theoremstyle{remark}
\newtheorem{remark}[theorem]{Remark}
\theoremstyle{plain}
\newtheorem*{claim}{Claim}

\DeclareMathOperator{\Ann}{Ann}
\DeclareMathOperator{\Fitt}{Fitt}
\DeclareMathOperator{\rad}{rad}
\DeclareMathOperator{\lcm}{lcm}
\DeclareMathOperator{\ord}{ord}
\DeclareMathOperator{\Tr}{Tr}

\DeclareMathOperator{\Gal}{Gal}
\DeclareMathOperator{\Frob}{Frob}

\DeclareMathOperator{\Supp}{Supp}
\DeclareMathOperator{\Diff}{Diff}

\newcommand{\F}{\mathbb{F}}
\newcommand{\Z}{\mathbb{Z}}

\newcommand{\D}{\Delta}
\newcommand{\EE}{\mathcal{E}}
\newcommand{\PP}{\mathcal{P}}
\newcommand{\eps}{\varepsilon}

\numberwithin{equation}{section}
\title[Scalar Carmichael conditions]{Scalar Carmichael conditions for finite modules and Drinfeld reductions}
\author{Su Hu}
\address{Department of Mathematics, South China University of Technology,
Guangzhou, Guangdong 510640, China}
\email{mahusu@scut.edu.cn}

\author{Junrong Luo}
\address{School of Mathematics and Statistics, Wuhan University,
Wuhan, Hubei 430072, China}
\email{junrong\_luo@whu.edu.cn}


\begin{document}
\begin{abstract}
We study the scalar identity $(a^{\#M}-a)M=0$ on a nonzero finite module $M$, where $a$ ranges over the scalar ring. The resulting criterion separates the roles of the annihilator and of the zeroth Fitting ideal and extends naturally to Drinfeld reductions. Over $\F_q[T]$, we give asymptotic expansions to every fixed order for the numbers of weighted Carmichael polynomials and of Carmichael polynomials in the sense of Bae--Hu--Sha. For an integral Drinfeld module $\phi$ of generic characteristic, we impose the identity on $\phi(\F_q[T]/g)$, where $g$ is squarefree and composite. We prove unconditionally that the number of such $g$ of degree $n$ is $O_{\phi,q}(q^n n^{-\delta_\phi})$ for an explicit $\delta_\phi>0$.

For the family $\phi_T=T+\D\tau^r$, we prove the sharper bound $O_{\phi,q}(q^n/n^4)$. Every admissible monic squarefree $u$ has at least $q^{\,n-O_{\phi,q,u}(n^{1-\delta})}$ completions in each of infinitely many degrees $n$, with a simultaneous version for any collection of such modules having only finitely many ranks. The same upper and completion bounds hold for a family obtained by Artin--Schreier descent. In the Carlitz case, sharpness of the exponent $4$ is deduced from the prime number theorem for polynomial shifts of Sawin and Shusterman and is stated separately. Additional applications concern universal moduli, simultaneous Carlitz generators, and residue-degree criteria in extensions.
\end{abstract}
\maketitle
\tableofcontents

\section{Introduction}\label{sec:intro}

\subsection{Background and motivation}\label{subsec:background}

By Fermat's little theorem, if $p$ is a prime number then $a^p\equiv a\pmod p$ for every $a\in\Z$. A composite integer $n$ enjoying the same congruence for all $a$ is called a Carmichael number, and Korselt's criterion characterizes them by the two conditions that $n$ be squarefree and that $p-1\mid n-1$ for every prime $p\mid n$. The function-field analogue has two genuinely different readings, because over $\Z$ the integer $n$ is both the modulus and the carrier of the exponent, while over $A=\F_q[T]$ these two roles are played by the polynomial $g$ and by the cardinality $q^{\deg g}$.

In the first reading the exponent is the cardinality of the quotient. This is the point of view of Bae--Hu--Sha \cite{BHS} (and the references therein): for composite $g$, the ring $\F_q[T]/g\F_q[T]$ is called Carmichael if it is not a field and $a^{\#(\F_q[T]/g)}=a$ for all $a$, and the resulting criterion is
\begin{equation}\label{eq:BHS}
g\ \text{is squarefree},\qquad \deg P\mid \deg g\quad(P\mid g).
\end{equation}
In the second reading the exponent is the element $g$ itself, acting through a Drinfeld module. This is the point of view of Hsu \cite{Hsu} for the Carlitz module and of Lucas \cite{Lucas} for general Drinfeld modules: one asks for $\phi_g(x)\equiv \phi_{r_{g,\phi}}(x)\pmod g$, where $r_{g,\phi}$ is a correction term built from the $L$-series of $\phi$. The two readings are summarized by the following table.

\begin{center}
\footnotesize
\setlength{\tabcolsep}{3pt}
\renewcommand{\arraystretch}{1.35}
\begin{tabular}{ccc}
\toprule
 & exponent $=$ cardinality $q^{\deg g}$ & exponent $=$ ring element $g-r_{g,\phi}$ \\
\midrule
ring $A/gA$ & Bae--Hu--Sha \cite{BHS} & --- \\
module $\phi(A/gA)$ & \textbf{this paper} & Hsu \cite{Hsu}, Lucas \cite{Lucas} \\
\bottomrule
\end{tabular}
\end{center}

The present paper concerns the lower-left entry. Its counting results have the following classical counterparts:
\begin{itemize}
\item the density-zero upper bounds for Drinfeld reductions are analogues of the Erd\H{o}s-type upper bound for Carmichael numbers, while Theorem~\ref{thm:weighted} sharpens the upper bound of Bae--Hu--Sha;
\item the lower bound $q^{n-O(n^{1-\delta})}$ along a subsequence plays the role of the Alford--Granville--Pomerance theorem \cite{AGP};
\item the question of which squarefree polynomials can occur as factors is the analogue of the results of Bae--Hu--Sha and of the $k$-tuple problems for Carmichael numbers.
\end{itemize}
The main new feature is the systematic use of the minimal polynomial $\mu_\phi(P)$ of the scalar action, rather than the Fitting generator $\chi_\phi(P)$, to control the local semisimplicity of Drinfeld reductions.

\subsection{The scalar identity}\label{subsec:scalar}

Let $A=\F_q[T]$, let $K=\F_q(T)$, and let $p$ be the characteristic of $\F_q$. A prime of $A$ will always mean a monic irreducible polynomial; $\pi_q(d)$ denotes the number of primes of degree $d$. Bae, Hu and Sha \cite[Theorems 2.1, 3.1 and 4.1]{BHS} study the identity $x^{\#R}=x$ on a finite ring $R$. For $R=A/gA$, with $g$ monic and composite of degree $n$, their criterion is \eqref{eq:BHS}. The same identity on $A/gA$ can be tested using the scalar-multiplication operators. Unlike the product of two elements, these operators make sense on any module. For a nonzero finite module $M$ over a commutative ring $B$, we therefore consider
\begin{equation}\label{eq:SC}
(SC)\qquad (a^{\#M}-a)M=0\qquad(a\in B).
\end{equation}
The exponent is the cardinality of the module, not the cardinality of the image of $B$. This distinction is essential when a simple constituent occurs more than once; see Example~\ref{ex:distinction}.

Our main application concerns an integral Drinfeld module
\[
\phi:A\longrightarrow A\{\tau\},\qquad
\phi_T=T+a_1\tau+\cdots+a_r\tau^r,\qquad a_r\ne 0,
\]
where $\tau x=x^q\tau$ in the skew polynomial ring and $\tau$ acts on points by $x\mapsto x^q$. At a prime $P$ put $k_P=A/PA$, and write $\mu_\phi(P)$ for the monic generator of $\Ann_A\phi(k_P)$. For squarefree $g$ of degree $n$, our condition becomes
\begin{equation}\label{eq:mainlocal}
\mu_\phi(P)\mid T^{q^n}-T\qquad(P\mid g).
\end{equation}
Here Frobenius acts on the scalar parameter in $A$. Applying the $q^n$-power map directly to the underlying ring $A/gA$ instead would simply recover \eqref{eq:BHS}, independently of $\phi$.

For comparison, Hsu \cite{Hsu} uses the Fermat congruence $C_{g-1}(x)\equiv 0\pmod g$ for the Carlitz module $C_T=T+\tau$, and Lucas \cite[Definition 9 and Proposition 10]{Lucas} uses $\phi_{g-r_{g,\phi}}$ with an arithmetic correction obtained from local Fitting generators. In the notation of that work,
\[
r_{P,\phi}=P-\chi_\phi(P),\qquad (\chi_\phi(P))=\Fitt_A^0\phi(k_P),\qquad \chi_\phi(P)\ \text{monic},
\]
and $r_{g,\phi}=\prod_{P\mid g}r_{P,\phi}$ for squarefree $g$. His Korselt criterion is
\[
\mu_\phi(P)\mid g-r_{g,\phi}\qquad(P\mid g),
\]
while the Fitting generator $\chi_\phi(P)$ appears only in the definition of $r_{P,\phi}$ and in a sufficient condition. The comparison is therefore as follows.

\begin{table}[ht]
\centering
\small
\setlength{\tabcolsep}{3pt}
\renewcommand{\arraystretch}{1.35}
\begin{tabular}{p{3.2cm}p{4.5cm}p{5.1cm}}
\toprule
 & this paper, condition \eqref{eq:mainlocal} & Lucas \cite{Lucas} \\
\midrule
local test & $\mu_\phi(P)\mid T^{q^n}-T$ & $\mu_\phi(P)\mid g-r_{g,\phi}$ \\
right-hand side & depends only on $n=\deg g$ & depends on the global $L$-series coefficient $r_{g,\phi}$ \\
repeated factors in $\mu_\phi(P)$ & excluded (semisimplicity is required) & allowed \\
prime modulus $P$ & need not pass & always passes (Fermat's little theorem) \\
\bottomrule
\end{tabular}
\caption{Comparison with Lucas's Korselt criterion.}
\end{table}

In particular, a prime modulus need not pass our test. The conditions of Hsu and Lucas are Fermat congruences in the ring element. For instance, when $g=P$ the right-hand side of Lucas's divisibility condition is $P-r_{P,\phi}=\chi_\phi(P)$, which is always divisible by $\mu_\phi(P)$.
Here the analogue of a prime is a simple module, and a reduction $\phi(k_P)$ need not be simple. On its own, $\phi(k_P)$ satisfies \eqref{eq:SC} if and only if $\mu_\phi(P)$ is squarefree and the degrees of its irreducible factors divide $\deg P$. When $P$ divides a squarefree modulus $g$, the same degrees must divide $\deg g$ in \eqref{eq:mainlocal}. Thus a repeated factor of $\mu_\phi(P)$ rules out $P$ altogether, whereas the divisibility conditions on the degrees depend on the choice of $g$.

For a given monic squarefree $u$, let $F_\phi(n;u)$ count the monic squarefree composite $g$ of degree $n$ divisible by $u$ and satisfying \eqref{eq:mainlocal}. Write $F_\phi(n)=F_\phi(n;1)$. We call $u$ \emph{admissible} for $\phi$ if $\mu_\phi(P)$ is squarefree for every $P\mid u$; the unit $1$ is admissible. We include primes of bad reduction for the displayed integral model. For fixed $\phi$ the same asymptotic conclusions hold if we omit these finitely many primes and take $u$ coprime to them.

\subsection{Main results}\label{subsec:main}

\begin{theorem}[Main theorem]\label{thm:main}
For each fixed $\phi$ as above there exists $\delta_\phi>0$ such that
\[
 F_\phi(n)\ll_{\phi,q} q^n n^{-\delta_\phi}.
\]
For the family
\[
 \phi_T=T+\D\tau^r,\qquad 0\ne\D\in A,\qquad r\ge1,
\]
the following assertions hold with some $\delta=\delta(q)>0$.
\begin{enumerate}[(1)]
\item For each fixed $\phi$ in this family, $F_\phi(n)\ll_{\phi,q}q^n/n^4$.
\item A monic squarefree $u$ divides a scalar Carmichael polynomial for $\phi$ if and only if $u$ is admissible for $\phi$. For each admissible $u$,
\[
 F_\phi(n;u)\ge q^{\,n-O_{\phi,q,u}(n^{1-\delta})}
\]
for infinitely many $n$, even if we count only $g$ satisfying \eqref{eq:BHS}.
\item Let $\mathcal R$ be a finite set of positive integers and let $\mathcal F$ be any nonempty collection of modules in this family with ranks in $\mathcal R$. If a monic squarefree $u$ is admissible for every member of $\mathcal F$, then for infinitely many $n$ there are at least
\[
 q^{\,n-O_{q,\mathcal R,u}(n^{1-\delta})}
\]
distinct monic squarefree composite polynomials $g$ of degree $n$ divisible by $u$ which satisfy \eqref{eq:BHS} and are scalar Carmichael for every $\psi\in\mathcal F$.
\end{enumerate}
\end{theorem}

All three assertions of Theorem~\ref{thm:main} hold without any unproved hypothesis; in particular the first bound is obtained for every fixed $\phi$ from the completely split primes in a single torsion field. To see how $\delta_\phi$ may be chosen, fix a prime $Q$, say $Q=T$, and put $D=[K(\phi[Q^2]):K]$. By Theorem~\ref{thm:torsion} we may take $\delta_\phi=1/D$ if $D>1$, while if $D=1$ only finitely many moduli occur.\footnote{The finiteness of $\phi(K)_{\mathrm{tors}}$ \cite{Poonen} implies that $D>1$ for all but finitely many $Q$. This argument requires no hypothesis on the endomorphism ring of $\phi$.}

For $\phi_T=T+\D\tau^r$ the bound $F_\phi(n)\ll_{\phi,q}q^n/n^4$ in (1) gives density zero. On the other hand, for every admissible $u$ we have
\[
 \limsup_{n\to\infty} F_\phi(n;u)^{1/n}=q.
\]
Indeed, the lower bound $q^{\,n-O_{\phi,q,u}(n^{1-\delta})}$ in (2) holds along a sequence of degrees even with \eqref{eq:BHS} imposed. Under the hypotheses of (3), both the degrees and the products can be chosen in common. The restriction to a subsequence is necessary: $F_\phi(n)=0$ for all sufficiently large prime integers $n$ (Proposition~\ref{prop:primedegree}).
By \cite[Theorem 4.2]{BHS}, every monic squarefree $u$ divides infinitely many Carmichael polynomials in the sense of Bae--Hu--Sha. For the Carlitz module the corresponding condition is that $P-1$ be squarefree for every $P\mid u$ (Corollary~\ref{cor:carlitz}). Thus, for any fixed prime $Q$, no prime $P\equiv1\pmod{Q^2}$ can divide a scalar Carmichael polynomial for $C$; see Example~\ref{ex:two}. The same example shows that neither \eqref{eq:BHS} nor \eqref{eq:carlitz} implies the other. Nevertheless, any finite set of primes $P$ with $P-1$ squarefree can be completed to a polynomial satisfying both conditions.

The exponent $4$ in Theorem~\ref{thm:main}(1) is best possible in the following sense. The following sharpness statement uses an additional external input, namely \cite[Theorem 1.1]{SawinShusterman}; we state it separately because Theorem~\ref{thm:main} does not depend on that input.

\begin{theorem}[Carlitz case; sharpness]\label{thm:carlitzsharp}
Let $\mathcal T_q(d)$ count the primes $P$ of degree $d$ for which $P-1$ is prime, and put
\[
 \mathfrak S_q(1)=\prod_Q\frac{1-2q^{-\deg Q}}{(1-q^{-\deg Q})^2}.
\]
\begin{enumerate}[(1)]
\item For every $q$ and every $n\ge1$,
\[
 F_C(n)=\begin{cases}
 \displaystyle\binom{\mathcal T_q(n/2)}2+O_q(q^n/n^5)&(2\mid n),\\[4pt]
 O_q(q^n/n^5)&(2\nmid n).
 \end{cases}
\]
\item For $q=2$ one has $F_C(n)\ll_J q^n/n^J$ for every fixed $J$.
\item If $p$ is odd and $q>685090p^2$, then
\[
 F_C(n)\sim 8\,\mathfrak S_q(1)^2\,\frac{q^n}{n^4}
 \qquad(n\to\infty,\ 2\mid n).
\]
\end{enumerate}
Item (3) depends on \cite[Theorem 1.1]{SawinShusterman}. In particular, in that range the exponent $4$ in Theorem~\ref{thm:main}(1) cannot be improved; and the exponent $4$ is best possible for any $q$ with $\mathcal T_q(d)\gg_q q^d/d^2$.
\end{theorem}

We also give a quantitative comparison with \eqref{eq:BHS}. In the notation of Section~\ref{sec:weighted}, $B_q(n)$ is exactly the count $C_q(n)$ of Bae--Hu--Sha, whereas $W_q(n)$ allows repetitions among the prime factors, still requiring at least two distinct primes. By Theorem~\ref{thm:weighted} the two counts have the same asymptotic expansion to every fixed order. In particular, $0\le W_q(n)-B_q(n)\ll_{q,J}q^n/n^J$ for every fixed integer $J\ge2$. As composite $n$ tends to infinity with fixed least prime factor $\ell$, we have
\[
 H_q(n)=\frac{\ell^\ell}{\ell!}\frac{q^n}{n^\ell}
        +O_{q,\ell}(q^n/n^{\ell+1})
 \qquad(H_q\in\{B_q,W_q\}).
\]
Uniformly in $n$ we have $B_q(n)\le W_q(n)\ll_q q^n/n^2$. These estimates refine \cite[Theorems 4.5 and 4.6]{BHS}.

\subsection{Strategy of the proof}\label{subsec:strategy}

We record the route through the paper; the reader may consult it whenever a cross reference appears.
\begin{itemize}
\item[(i)] \emph{Finite modules.} Theorem~\ref{thm:finite}: the scalar identity is equivalent to radicality of $\Ann_BM$ together with the divisibilities $\#k-1\mid \#M-1$ for the residue fields $k$ in the support. For a Dedekind domain this says that $\Ann$ is squarefree and that the divisibility holds for $\#(B/\Fitt_B^0M)$ (Corollary~\ref{cor:dedekind}).
\item[(ii)] \emph{Local criterion.} Lemma~\ref{lem:U} translates the identity into an operator congruence for the minimal polynomial of the $T$-action. For $\phi(A/gA)$ this gives Proposition~\ref{prop:local}: \eqref{eq:mainlocal} holds if and only if every $\mu_\phi(P)$ is squarefree with factor degrees dividing $n$. Here the minimal polynomial replaces the Fitting generator.
\item[(iii)] \emph{Obstruction.} Theorem~\ref{thm:torsion}: primes splitting completely in $K(\phi[Q^2])$ force $Q^2\mid\mu_\phi(P)$; Chebotarev gives the density $1/D$ of such primes, and the Brun--Titchmarsh-type Lemma~\ref{lem:sieve} converts it into the upper bound of Theorem~\ref{thm:main}.
\item[(iv)] \emph{Cycle decomposition.} Lemma~\ref{lem:cycle}: for $\phi_T=T+\D\tau^r$ the minimal polynomial is the least common multiple of $h=(r,\deg P)$ factors of the shape $B_i-c_i$, each of which is the minimal polynomial of one cyclic block. This replaces the local module by a single explicitly described irreducible-type factor.
\item[(v)] \emph{Factor-degree patterns.} Lemma~\ref{lem:patterns} together with the rigidity Lemma~\ref{lem:rigidity} reduces a count of Carmichael polynomials to a count of polynomials whose factor degrees satisfy an exact unit-fraction identity; Lemma~\ref{lem:listbound} then sieves the last irreducible factor of each block and gains $\ge n^2$ on average. This yields Theorem~\ref{thm:main}(1).
\item[(vi)] \emph{Completion.} Theorem~\ref{thm:twodegree}: if suitable prime sets of two coprime degrees are available, pigeonholing the local degree sets gives a common modulus $L$ and a common degree $n$, and products of $\approx n/d$ primes of each degree complete $u$; Lemma~\ref{lem:shifts} supplies such prime sets with a bounded number of factors and no medium-degree factors. This yields Theorem~\ref{thm:main}(2),(3).
\item[(vii)] \emph{Generators and extensions.} Lemma~\ref{lem:division} (division fields), Lemma~\ref{lem:nonvanishing} and Lemma~\ref{lem:wieferich} (lifting to prime powers) give Theorem~\ref{thm:short}, Proposition~\ref{prop:lift}, and Theorem~\ref{thm:density}; Proposition~\ref{prop:extension} and Proposition~\ref{prop:residuedegrees} treat the behaviour under constant extensions.
\end{itemize}

\subsection{Notation}\label{subsec:notation}

\begin{center}
\small
\setlength{\tabcolsep}{4pt}
\renewcommand{\arraystretch}{1.2}
\begin{tabular}{p{3.2cm}p{9.7cm}}
\toprule
$A,K,\F_q,p$ & $A=\F_q[T]$, $K=\F_q(T)$, $q$ the cardinality of the coefficient field, $p=\operatorname{char}\F_q$ \\
prime & monic irreducible polynomial of $A$; $\pi_q(d)=\#\{P:\deg P=d\}$ \\
$B,M$ & commutative ring with $1$; finite $B$-module (finite as a set) \\
$\Ann_BM,\ \Fitt_B^0M$ & annihilator; zeroth Fitting ideal ($\Fitt_A^0V$ is generated by the characteristic polynomial) \\
$(SC)$ & the scalar identity $(a^{\#M}-a)M=0$ for all $a\in B$, eq.~\eqref{eq:SC} \\
$\phi,\ \mu_\phi(P),\ \chi_\phi(P)$ & integral Drinfeld module; monic generator of $\Ann_A\phi(k_P)$; monic generator of $\Fitt_A^0\phi(k_P)$ \\
$F_\phi(n;u),\ J_\phi(n;u)$ & counts of monic squarefree composite $g$ of degree $n$, divisible by $u$, passing \eqref{eq:mainlocal}; for $J_\phi$, passing \eqref{eq:BHS} as well \\
\text{admissible} & $\mu_\phi(P)$ squarefree for every $P\mid u$ \\
$D(P),\ D_P,\ \widetilde D(P)$ & degree set of the prime factors of $\mu_\phi(P)$; a chosen enlargement containing $D(P)\cup\{\deg P\}$; the union of the degree sets of $P-c$, $c\in\F_q$ \\
$\PP_n,\ \EE,\ b_0,\ r_0,\ C_0$ & a set of primes of degree $<n$; a finite exceptional set of primes; three fixed positive constants \\
$h_P,\ H_P$ & $h_P\le r_0$ and $H_P\in\F_{q^{h_P}}[X]$ monic with $h_P\deg H_P=\deg P$ \\
$t(f),\ s_P,\ j_P$ & $t(f)=\sum_{P\mid f,P\notin\EE}b_P\Omega(H_P)$; the weighted sum of the short blocks; the number of long blocks of $H_P$ \\
$V_J,\ D_J$ & the bound for the denominators of Lemma~\ref{lem:patterns} and the bound $b_0\lcm(1,\ldots,V_J)$ for their common denominator \\
$\delta,\ \eta,\ M_{\max},\ \gamma$ & the loss in Theorem~\ref{thm:main}; the sieve level in Lemma~\ref{lem:shifts}; the bound for $\Omega(P-c)$; the degree window in Theorem~\ref{thm:short} \\
$\mathcal T_q(d),\ \mathfrak S_q(1)$ & primes $P$ of degree $d$ with $P-1$ prime; the twin-prime constant of Theorem~\ref{thm:carlitzsharp} \\
\bottomrule
\end{tabular}
\end{center}

We write $X\ll_sY$ synonymously with $X=O_s(Y)$; subscripts indicate the parameters on which the implied constants may depend.

Sections~\ref{sec:finite}--\ref{sec:completion} develop the finite-module and local criteria, prove the weighted-count asymptotics, and culminate in the proof of Theorem~\ref{thm:main}; Section~\ref{sec:completion} also treats universal polynomials and a family obtained by descent. We state the results on prescribed Carlitz generators in Subsection~\ref{subsec:generators} and prove them in Section~\ref{sec:generators}. Section~\ref{sec:extensions} deals with extensions of the residue fields, and Section~\ref{sec:rank1} discusses higher-dimensional actions and further questions.

\section{The finite-module criterion}\label{sec:finite}

All rings in this section are commutative with identity, and modules are unital. A finite module is finite as a set.

\begin{definition}\label{def:scalarCarmichael}
A nonzero finite $B$-module satisfying \eqref{eq:SC} is called a \emph{scalar Carmichael module} if its support contains at least two maximal ideals. We use the term \emph{scalar identity} for \eqref{eq:SC} alone.
\end{definition}

The support convention excludes vector spaces over just one residue field. For a nonzero cyclic module $B/I$ it gives precisely the nonfield restriction of \cite[Definition 1.3]{BHS} once \eqref{eq:SC} holds.

\begin{theorem}\label{thm:finite}
Let $M$ be a nonzero finite $B$-module of cardinality $N$. The following are equivalent.
\begin{enumerate}[(1)]
\item $M$ satisfies \eqref{eq:SC}.
\item $\Ann_B M$ is radical, and $\#(B/\mathfrak m)-1\mid N-1$ for every maximal ideal $\mathfrak m$ in the support of $M$.
\item There are distinct maximal ideals $\mathfrak m_i$ with finite residue fields $k_i$ of sizes $q_i$ and positive integers $b_i$ such that
\[
M\simeq \bigoplus_{i=1}^s k_i^{b_i},\qquad
q_i-1\mid \prod_{j=1}^s q_j^{b_j}-1\quad(1\le i\le s).
\]
\end{enumerate}
\end{theorem}

\begin{proof}
The scalar image $D=B/\Ann_B M$ embeds in the finite endomorphism ring of the additive group of $M$. Condition \eqref{eq:SC} says $x^N=x$ for every $x\in D$. Iteration gives $x^{N^k}=x$ for all $k\ge1$. If $x$ is nilpotent and $x^t=0$, choosing $k$ with $N^k\ge t$ yields $x=x^{N^k}=0$; recall that $N>1$. Thus $D$ is a finite reduced ring, hence a product of its residue fields.

\emph{$(1)\Rightarrow(3)$.} Since $D$ is reduced and finite, $D\simeq\prod_{i=1}^s k_i$ where each $k_i$ is a finite field. The idempotents of this product decompose $M$ as $\bigoplus_{i=1}^s M_i$, where each $M_i$ is a nonzero $k_i$-vector space of some dimension $b_i>0$ (nonzero by faithfulness of $M$ over $D$). Then $N=\prod_i q_i^{b_i}$. The identity $x^N=x$ on the field $k_i$ holds if and only if $q_i-1\mid N-1$, by cyclicity of $k_i^\times$.

\emph{$(3)\Rightarrow(2)$.} The direct sum decomposition shows $\Ann_B M=\bigcap_i\Ann_B(k_i^{b_i})$ is radical, since each factor corresponds to a residue field. Condition (3) directly gives $q_i-1\mid N-1$ for each maximal ideal $\mathfrak m_i$ in the support, with $\#(B/\mathfrak m_i)=q_i$.

\emph{$(2)\Rightarrow(1)$.} Radicality of $\Ann_B M$ implies $D$ is reduced, hence a product of fields. The divisibility condition $\#(B/\mathfrak m)-1\mid N-1$ for each field factor ensures $x^N=x$ holds in each component.
\end{proof}

\begin{remark}[Comparison with Bae--Hu--Sha]\label{rem:finiteBHS}
When $B=A$ and $M=A/gA$ for monic squarefree composite $g$, Theorem~\ref{thm:finite} reduces to the Korselt criterion of \cite[Theorem 4.1]{BHS}. For a Drinfeld reduction $M$, the cardinalities of $M$ and $A/\Ann_A M$ can differ; in the semisimple case they differ precisely when some simple constituent occurs with multiplicity greater than one.
\end{remark}

\begin{corollary}\label{cor:dedekind}
Let $B$ be a Dedekind domain with finite residue fields, and let $M$ be a nonzero finite torsion module. Write $N(I)=\#(B/I)$ for nonzero ideals. Then \eqref{eq:SC} is equivalent to
\[
\Ann_B M\text{ squarefree},\qquad
N(\mathfrak p)-1\mid N(\Fitt_B^0M)-1\quad(\mathfrak p\mid\Ann_B M).
\]
\end{corollary}

\begin{proof}
Over a Dedekind domain, any finite torsion module has a primary decomposition. At each prime $\mathfrak p$, localization at $\mathfrak p$ allows us to write the $\mathfrak p$-primary component as a direct sum of cyclic modules
\[
\bigoplus_{j=1}^{t_{\mathfrak p}} B/\mathfrak p^{e_j},\qquad 1\le e_1\le\cdots\le e_{t_{\mathfrak p}}.
\]
\begin{claim}
The annihilator of this component is $\mathfrak p^{e_{t_{\mathfrak p}}}$, and the $\mathfrak p$-valuation of the zeroth Fitting ideal is $\sum_j e_j$.
\end{claim}
Since $B$ is a Dedekind domain, $B/\mathfrak p^e$ has length $e$ over $B_{\mathfrak p}$, and the rank-one presentation $B_{\mathfrak p}\xrightarrow{\ \mathfrak p^e\ }B_{\mathfrak p}$ shows that the maximal exponent gives the annihilator; the Fitting ideal of a direct sum is the product of the Fitting ideals by the additivity of the determinant, which gives the asserted valuation sum.

The annihilator $\Ann_B M$ is squarefree precisely when all $e_j=1$. Each quotient $\mathfrak p^{i-1}/\mathfrak p^i$ has cardinality $N(\mathfrak p)$ for $1\le i\le e_j$, so the $\mathfrak p$-primary component has cardinality $N(\mathfrak p)^{\sum_j e_j}$. Taking the product over all primes gives $\#M=N(\Fitt_B^0M)$, since $\Fitt_B^0M$ is the product of all $\mathfrak p^{\sum_j e_j}$. Theorem~\ref{thm:finite} now gives the claimed equivalence.
\end{proof}

\begin{example}\label{ex:distinction}
The $\Z$-module $(\Z/3\Z)^2\oplus\Z/5\Z$ has cardinality $45$, and both $2$ and $4$ divide $44$. Its scalar image is $\Z/15\Z$, which is not a Carmichael ring since $4\nmid 14$. Replacing $\#M$ in \eqref{eq:SC} by the cardinality of the scalar image would therefore lose information.
\end{example}

\begin{proposition}\label{prop:power}
For a nonzero finite semisimple $M$ put
\[
L=\lcm_{\mathfrak m\in\Supp M}\bigl(\#(B/\mathfrak m)-1\bigr).
\]
Some positive direct power $M^{\oplus k}$ satisfies \eqref{eq:SC} if and only if $\gcd(\#M,L)=1$. In that case, the possible $k$ are precisely the positive multiples of $\ord_L(\#M)$, where the order is $1$ for $L=1$.
\end{proposition}

\begin{proof}
The support is unchanged and the new cardinality is $(\#M)^k$. Apply Theorem~\ref{thm:finite} to obtain $(\#M)^k\equiv 1\pmod L$.
\end{proof}

\begin{remark}[Comparison with Bae--Hu--Sha]\label{rem:powerBHS}
Corollary 2.2 of \cite{BHS} exhibits finite rings none of whose nontrivial ideals is Carmichael. By Proposition~\ref{prop:power}, for a nonzero finite semisimple module $M$ the existence of a positive direct power satisfying \eqref{eq:SC} depends only on $\Supp M$: the condition $\gcd(\#M,L)=1$ is independent of the positive multiplicities. The multiplicities may, however, affect whether $M$ itself satisfies \eqref{eq:SC}.
\end{remark}

\section{Weighted polynomials and ordinary scalar actions}\label{sec:weighted}

Return to $A=\F_q[T]$. For a monic nonconstant polynomial $f=\prod_P P^{b_P}$ put
\[
M_f=\bigoplus_{P\mid f}(A/PA)^{b_P}.
\]
Its zeroth Fitting ideal is $(f)$ and its annihilator is $(\rad f)$. It need not be the cyclic module $A/fA$. We call $f$ \emph{weighted Carmichael} if $M_f$ is a scalar Carmichael module. Since $q^d-1\mid q^n-1$ if and only if $d\mid n$, the condition is exactly
\begin{equation}\label{eq:weighted}
\#\{P:P\mid f\}\ge 2,\qquad \deg P\mid \deg f\quad(P\mid f).
\end{equation}
For example, if $\deg P=2$ and $\deg Q=3$, then $P^3Q^2$ satisfies \eqref{eq:weighted}, but $PQ$ does not. On any prescribed support of at least two primes, infinitely many choices of multiplicities work: take $b_P$ to be any positive multiple of $D/\deg P$ where $D$ is the least common multiple of the degrees.

Let $W_q(n)$ count the monic polynomials in \eqref{eq:weighted} of degree $n$, $B_q(n)$ the squarefree ones, and $\pi_q(d)$ the number of primes of degree $d$. Thus $W_q(n)$ also counts scalar Carmichael modules of $\F_q$-dimension $n$ up to $A$-isomorphism. Unique factorization gives, for $n\ge 2$,
\[
W_q(n)=[z^n]\prod_{d\mid n}(1-z^d)^{-\pi_q(d)}-\sum_{d\mid n}\pi_q(d),
\]
\[
B_q(n)=[z^n]\prod_{d\mid n}(1+z^d)^{\pi_q(d)}-\pi_q(n).
\]
The first subtraction removes all prime powers. For prime $n$, for instance,
\[
W_q(n)=\binom{n+q-1}{q-1}-q,\qquad B_q(n)=\binom{q}{n}.
\]

\subsection{Factor degrees of the attached polynomials}\label{subsec:patterns}

We first consider the degrees of the irreducible factors of a polynomial $H_P$ attached to a prime $P$. Here we take $H_P=P$; for the Carlitz count in Subsection~\ref{subsec:pairs} we shall take $H_P=P-1$. The more general choice below will be used for the cycles in Section~\ref{sec:family}.
Fix positive integers $r_0,b_0,C_0$ and a finite set $\EE$ of primes. Put $E=\prod_{P\in\EE}P$. For each $n$ let $\PP_n$ be a set of primes of degrees less than $n$. To each $P\in\PP_n\setminus\EE$ attach a pair $(h_P,H_P)$, where $h_P$ is an integer and
\[
 1\le h_P\le r_0,\qquad
 H_P\in\F_{q^{h_P}}[X]\ \text{monic},\qquad
 h_P\deg H_P=\deg P.
\]
For each $n$ suppose that at most $C_0$ primes give the same pair and that every irreducible factor $Q$ of $H_P$ over $\F_{q^{h_P}}$ satisfies $\deg Q\mid b_0n$.
Write $\Omega(H)$ for the number of irreducible factors of $H$, counted with multiplicity over the indicated field. For $H_P$ this field is $\F_{q^{h_P}}$. For a monic polynomial $f=\prod_P P^{b_P}$ supported on $\PP_n$ put
\[
 t(f)=\sum_{\substack{P\mid f\ P\notin\EE}}b_P\Omega(H_P).
\]

The following elementary lemma is the arithmetic input behind the rigidity phenomenon. It is used to rule out the possibility that an exact identity between unit fractions can be perturbed by very small summands.

\begin{lemma}[Rigidity of unit-fraction sums]\label{lem:rigidity}
Fix positive integers $t_0,r_0,b_0$. There exist $V\ge1$ and $\eta>0$, depending on $t_0,r_0,b_0$, with the following property. If $1\le t\le t_0$, if $h_1,\ldots,h_t\in\{1,\ldots,r_0\}$ and $v_1,\ldots,v_t$ are positive integers such that
\[
1-\eta\le \sum_{i=1}^t\frac{h_ib_0}{v_i}\le 1,
\]
then $v_i\le V$ for every $i$.
\end{lemma}

\begin{proof}
We argue by induction on $t_0$, the case $t_0=1$ being immediate: if $h_1b_0/v_1\ge1-\eta$ with $\eta<\tfrac12$, then $v_1\le 2r_0b_0$.

Assume the assertion for $t_0-1$, with constants $V',\eta'$. Put
\[
 \eta=\min\Bigl(\eta',\,\frac12,\,\frac{1}{2D}\Bigr),\qquad D=b_0\,\lcm(1,\ldots,V'),
\]
and suppose for contradiction that for every $V$ there are $t\le t_0$, $h_i\le r_0$ and positive integers $v_i$ with $\sum_i h_ib_0/v_i\in[1-\eta,1]$ and $\max v_i>V$. By the induction hypothesis we must have $t=t_0$. Choose such tuples with $\max v_i\to\infty$. Passing to a subsequence, we may assume that each $h_i$ is constant and that each $v_i$ is either eventually constant or tends to infinity. Let $S$ be the set of indices of the second kind and $S'$ its complement, so that $S'\ne\emptyset$.
\begin{claim}
$S'= \{1,\ldots,t_0\}$.
\end{claim}
Indeed, the summands indexed by $S$ tend to $0$, so
\[
 s:=\sum_{i\in S'}\frac{h_ib_0}{v_i}=\lim_{m\to\infty}\sum_{i\le t_0}\frac{h_ib_0}{v_i}\in[1-\eta,1].
\]
If $S'\ne\{1,\ldots,t_0\}$, then $\vert{}S'\vert{}\le t_0-1$, and by the induction hypothesis (applied to the limiting configuration of $S'$, whose sum lies in $[1-\eta,1]\subseteq[1-\eta',1]$) all the $v_i$ with $i\in S'$ are at most $V'$. Hence $s$ is a rational number whose denominator divides $D$. Since $0\le 1-s\le\eta<1/D$, we deduce $s=1$. But the full sum is $s$ plus the positive summands indexed by $S$, which is strictly larger than $1$ for large $m$, a contradiction.

By the claim all $v_i$ are eventually constant, contradicting $\max v_i\to\infty$. This proves the lemma with the constant $V$ produced by the finitely many limiting configurations of the above argument.
\end{proof}

\begin{lemma}[Factor degrees]\label{lem:patterns}
Under the above hypotheses, for each fixed integer $J\ge1$ there is a constant $V_J\ge1$ and a number $\eta_J>0$, both depending only on $q,r_0,b_0,C_0,\EE$ and $J$, such that all but $O_J(q^n/n^J)$ of the monic polynomials $f$ of degree $n$ supported on $\PP_n$ satisfy
\begin{equation}\label{eq:patterns}
 (f,E)=1,\qquad t(f)\le2J,\qquad
 \deg Q\ge\frac{b_0n}{V_J}\quad(P\mid f,\ Q\mid H_P).
\end{equation}
Here $Q$ runs over the irreducible factors of $H_P$ over $\F_{q^{h_P}}$. Put $S(f)=\sum_{P\mid f}b_Ps_P$, where $s_P$ is defined below. The exceptional set may be chosen so that every remaining $f$ satisfies $S(f)=0$ and so that every $f$ with $S(f)\ge\eta_Jn$ is excluded.
\end{lemma}

\begin{proof}
Choose $f$ uniformly from all $q^n$ monic polynomials of degree $n$ and write $b_P=\ord_P f$. For $1\le w_P<q^{\deg P}$ we have
\begin{equation}\label{eq:moment}
\mathbb E\prod_P w_P^{\ord_P f}
\le\prod_P\left(1+\frac{(w_P-1)q^{-\deg P}}{1-w_Pq^{-\deg P}}\right),
\end{equation}
where the products are over $\PP_n$. Indeed, expand $w^a=1+\sum_{i=1}^a(w^i-w^{i-1})$ and use $\mathbb P(R\mid f)\le q^{-\deg R}$ for every monic $R$.

Put $y=n^{3/4}$ and $z=n^{1/2}$. For $P\notin\EE$ let $j_P$ count the factors of $H_P$ of degree $k>y$ and let $s_P$ be the sum of $h_Pk$ over the remaining factors, with multiplicity in both cases. For $P\in\EE$ put $j_P=0$, $s_P=\deg P$. We claim that
\[
\sum_P q^{-\deg P}e^{s_P/y}\le n^{o(1)},\qquad
\sum_P q^{-\deg P}(z^{j_P}-1)\le n^{-1/4+o(1)}.
\]
\begin{claim}
Both estimates hold.
\end{claim}
For fixed $h=h_P$ put $b=q^h$. We may sum over all monic $H$ with factor degrees dividing $b_0n$, at the cost of a factor $C_0$. The unweighted sum is
\[
Z=\prod_{k\mid b_0n}(1-b^{-k})^{-\pi_b(k)}
 \le\exp\left(O\left(\sum_{k\mid b_0n}1/k\right)\right)=n^{o(1)}.
\]
Indeed $\pi_b(k)\le b^k/k$, and on ordering the divisors their reciprocal sum is at most $1+\log\tau_0(b_0n)$, where $\tau_0(N)=N^{o(1)}$ counts divisors. For the first estimate replace $b^{-k}$ by $b^{-k}e^{hk/y}$ for $k\le y$. Here $hk\le r_0y$, so $e^{hk/y}b^{-k}\le (e^{r_0/y}q^{-1})^k\le(3/4)^k$ for large $y$: the numbers $b^{-k}e^{hk/y}$ are bounded away from one and $e^{hk/y}\le e^{r_0}$, so the same bound holds. For the second, replacing $b^{-k}$ by $zb^{-k}$ for $k>y$ increases $\log Z$ by
\[
O\left(z\sum_{\substack{k\mid b_0n\\k>y}}1/k\right)
 \ll z\tau_0(b_0n)/y.
\]
Subtracting $Z$ from the weighted sum gives the second estimate, since $Z\ge1$ and $Z\le n^{o(1)}$. The exceptional primes contribute $O(1)$ to the first sum and zero to the second, because for $P\in\EE$ the weight $e^{s_P/y}$ equals $e^{\deg P/y}=1+O(1/y)$.

In \eqref{eq:moment} the denominators for either weight are bounded away from zero since $s_P\le\deg P$ and $j_P\le\deg P/y$: indeed $w_Pq^{-d}\le e^{d/y}q^{-d}\le(3/4)^d$ and $z^{j_P}q^{-d}\le z^{d/y}q^{-d}=(z^{1/y}q^{-1})^{d}\le(3/4)^d$ for large $n$. Thus for fixed $\eps>0$,
\[
\begin{aligned}
\mathbb P\left(\sum_P b_P j_P>2J\right)&\ll_J z^{-2J-1},\\
\mathbb P\left(\sum_P b_Ps_P\ge\eps n\right)
 &\le\exp(-\eps n^{1/4}+n^{o(1)}).
\end{aligned}
\]
Here the first bound uses $\mathbb Ez^{\sum b_Pj_P}\le\exp(O(n^{-1/4+o(1)}))$. For the second, inserting the weights $e^{s_P/y}$ in the Euler products estimated above gives $\mathbb E e^{\sum b_Ps_P/y}\le n^{o(1)}$; Markov's inequality then yields the displayed bound.

Now let $f$ be supported on $\PP_n$ with $J_{\mathrm{long}}(f):=\sum_Pb_Pj_P\le2J$ and $S(f)<\eps n$. Let $k_1,\ldots,k_r$ be the degrees, with multiplicity, of the factors of the $H_P$ ($P\mid f$, $P\notin\EE$) of degree exceeding $y$, and let $h_1,\ldots,h_r$ be the corresponding values of $h_P$. Thus $r=J_{\mathrm{long}}(f)$. By hypothesis $k_i\mid b_0n$; put $v_i=b_0n/k_i$, an integer with $v_i<b_0n^{1/4}$. Counting degrees of the factors of $f$ gives the exact identity
\begin{equation}\label{eq:degcount}
 \sum_{i=1}^r h_ik_i=n-S(f),
 \qquad\text{equivalently}\qquad
 \sum_{i=1}^r\frac{h_ib_0}{v_i}=1-\frac{S(f)}n .
\end{equation}
\begin{claim}
If $f$ satisfies $J_{\mathrm{long}}(f)\le2J$ and $S(f)<\eps n$, and if $\eps>0$ is sufficiently small in terms of $J,b_0,r_0$, then $v_i\le V_J$ for all $i$ and $S(f)=0$.
\end{claim}
Apply Lemma~\ref{lem:rigidity} with $t_0=2J$: this produces $V_J$ and $\delta_J>0$ such that the unit-fraction sum in \eqref{eq:degcount} forces $v_i\le V_J$ as soon as $\eps\le\delta_J$. Having fixed $V_J$, put $D_J=b_0\lcm(1,\ldots,V_J)$ and require in addition $\eps<1/D_J$. Then $\sum_ih_ib_0/v_i$ is a rational number with denominator dividing $D_J$, and by \eqref{eq:degcount} we have $1-\sum_ih_ib_0/v_i\in[0,\eps)\subset[0,1/D_J)$. Hence $\sum_ih_ib_0/v_i=1$ and $S(f)=0$. This is the claim.

Combining the two claims with $\eps$ (and hence $\eta_J$) chosen as above, all but $O_J(q^n/n^J)$ of the $f$ supported on $\PP_n$ have $J_{\mathrm{long}}(f)\le2J$ and $S(f)<\eps n$. For every remaining $f$, the second claim gives $v_i\le V_J$ and $S(f)=0$. Consequently there are no short factors and no factors from $\EE$; in particular $t(f)=J_{\mathrm{long}}(f)\le2J$, every factor satisfies $\deg Q\ge b_0n/V_J$, and $(f,E)=1$. The Markov bound also shows that every $f$ with $S(f)\ge\eta_Jn$ belongs to the excluded set. This completes the proof.
\end{proof}

Thus the factor degrees in \eqref{eq:patterns} have the form
\[
 k_i=\frac{b_0n}{v_i},\qquad
 \sum_{i=1}^{t(f)}\frac{h_ib_0}{v_i}=1,\qquad
 1\le h_i\le r_0,\quad 1\le v_i\le V_J.
\]
Only finitely many lists $(h_i,v_i)$ and groupings according to $P$ occur, independently of $n$.

\begin{theorem}\label{thm:weighted}
For each fixed integer $J\ge2$ and each $H_q\in\{B_q,W_q\}$ we have
\begin{equation}\label{eq:expansion}
 \frac{H_q(n)}{q^n}=
 \sum_{\substack{\sum_v m_v/v=1\\ \sum_v m_v<J}}
 \prod_v\frac{(v/n)^{m_v}}{m_v!}+O_{q,J}(n^{-J}),
\end{equation}
where $v$ runs over the divisors of $n$ greater than one and the $m_v$ are nonnegative integers. In particular, uniformly in $n$,
\[
 B_q(n)\le W_q(n)\ll_q q^n/n^2,\qquad
 0\le W_q(n)-B_q(n)\ll_{q,J}q^n/n^J.
\]
As composite $n$ tends to infinity with fixed least prime factor $\ell$, we have, for each $H_q\in\{B_q,W_q\}$,
\[
 H_q(n)=\frac{\ell^\ell}{\ell!}\frac{q^n}{n^\ell}
        +O_{q,\ell}(q^n/n^{\ell+1}).
\]
\end{theorem}

\begin{proof}
The prime degrees in \eqref{eq:weighted} are proper divisors of $n$. Apply Lemma~\ref{lem:patterns} with $h_P=b_0=1$, $H_P=P$ and $\EE=\varnothing$. Write $m_v$ for the number of factors of degree $k=n/v$, counted with multiplicity. Then $\sum_v m_v/v=1$.
For a given $k$ the number of choices is
\[
\binom{\pi_q(k)}{m_v}\quad\text{for }B_q,\qquad
\binom{\pi_q(k)+m_v-1}{m_v}\quad\text{for }W_q.
\]
The prime powers to be removed from the second count contribute at most $\sum_{k\le n/2}\pi_q(k)\ll_q q^{n/2}$. For $m_v>0$ in any of the remaining lists we have $k\gg_J n$. By $\pi_q(k)=q^k/k+O(q^{k/2}/k)$, both binomial coefficients divided by $q^{km_v}$ equal $k^{-m_v}/m_v!$ up to an exponentially small error.
After division by $q^n$, the total contribution of the remaining lists of length at least $J$ is $O_{q,J}(n^{-J})$. Indeed, all denominators satisfy $v\le V_J$, so each list with $\sum m_v\ge J$ contributes $\ll_J(V_J/n)^{\sum m_v}\ll_J n^{-J}$; only finitely many lists occur. All representations with fewer than $J$ terms have bounded denominators by the last paragraph of the preceding proof. This proves \eqref{eq:expansion}. At least two terms are needed. If the least prime factor is $\ell$, each summand $1/v$ is at most $1/\ell$, and equality with $\ell$ terms requires $m_\ell=\ell$. Take $J=\ell+1$.
\end{proof}

\begin{remark}[Comparison with Bae--Hu--Sha]\label{rem:weightedBHS}
We have $B_q(n)=C_q(n)$, where $C_q(n)$ counts the monic Carmichael polynomials of degree $n$ in \cite{BHS}. As composite $n$ tends to infinity with fixed least prime factor $\ell$, Theorem~\ref{thm:weighted} sharpens the lower bound $q^n/(2n)^\ell$ of \cite[Theorem 4.5]{BHS} to the asymptotic formula
\[
 B_q(n)=\frac{\ell^\ell}{\ell!}\frac{q^n}{n^\ell}
        +O_{q,\ell}(q^n/n^{\ell+1}).
\]
The products of $\ell$ distinct primes of degree $n/\ell$ used in the proof of that lower bound give the main term for both counts. No uniform asymptotic is asserted when $\ell$ grows with $n$.
The upper bound $q^n n^{-1/2+\eps}$ of \cite[Theorem 4.6]{BHS} for large composite $n$, with $0<\eps<1/2$, is replaced by $B_q(n)\le W_q(n)\ll_q q^n/n^2$ uniformly in $n$. More precisely, taking $J=4$ in \eqref{eq:expansion} gives, for each $H_q\in\{B_q,W_q\}$,
\[
 \frac{H_q(n)}{q^n}
 =\frac{2\mathbf 1_{2\mid n}}{n^2}
 +\frac{(9/2)\mathbf 1_{3\mid n}+16\mathbf 1_{4\mid n}
                     +36\mathbf 1_{6\mid n}}{n^3}
 +O_q(n^{-4}).
\]
The only representation of one as a sum of two unit fractions has denominators $(2,2)$. The three-term representations have denominators $(3,3,3)$, $(2,4,4)$ and $(2,3,6)$, up to order.
\end{remark}

\section{The scalar test on Drinfeld reductions}\label{sec:drinfeld}

For a finite $A$-module $V$ let $U$ denote the $\F_q$-linear endomorphism giving the action of $T$. Its minimal polynomial generates $\Ann_A V$, and its characteristic polynomial generates $\Fitt_A^0V$, by the presentation with matrix $TI-U$. We identify the indeterminate of either polynomial with $T$ when viewing it as an element of $A$.

\begin{lemma}\label{lem:U}
If $\dim_{\F_q}V=n>0$, the scalar identity is equivalent to $U^{q^n}=U$, or equivalently to $U$ being diagonalizable over $\F_{q^n}$.
\end{lemma}

\begin{proof}
Taking the scalar $T$ gives the operator identity, where the power means composition. Conversely $a(T)^{q^n}-a(T)=a(T^{q^n})-a(T)$ is divisible by $T^{q^n}-T$ for each $a\in A$. The latter polynomial splits with distinct roots in $\F_{q^n}$.
\end{proof}

\begin{definition}\label{def:drinfeldcarmichael}
A monic squarefree composite $g$ of degree $n$ is called \emph{scalar Carmichael} for $\phi$ if $\phi(A/gA)$ satisfies \eqref{eq:SC}, i.e.
\[
 \phi_{a^{q^n}}(x)=\varphi_a^{\circ q^n}(x)\equiv\varphi_a(x)\pmod g
 \qquad(a\in A,\ x\in A/gA).
\]
Here $a^{q^n}$ is the $q^n$-th power of $a$ in $A$, $\varphi_a$ is the $\F_q$-linear operator induced by $\phi_a$ on $A/gA$, and $\varphi_a^{\circ q^n}$ is its $q^n$-fold iterate; the two expressions agree because $\phi$ is a ring homomorphism, so that $\phi_{a^{q^n}}=\phi_a^{q^n}$ as elements of $A\{\tau\}$ and composition of operators corresponds to multiplication in $A\{\tau\}$.
\end{definition}

Squarefreeness of $g$ is imposed, not deduced from the scalar identity. For example, modulo $T^2$ the Carlitz operator sends $b+cT$ to $b+bT$ for $b,c\in\F_q$. It is idempotent, so the scalar identity holds there as well.

\begin{remark}[Why ``Carmichael''?]\label{rem:prime}
In the Fermat congruences of Hsu and Lucas a composite modulus passing the test behaves like a prime. In the scalar setting a finite simple module plays the role of a prime. Such a module is isomorphic to a residue field, and every nonzero finite direct sum of copies of it also satisfies \eqref{eq:SC}. This explains the support condition in Definition~\ref{def:scalarCarmichael}.
In Definition~\ref{def:drinfeldcarmichael} it is the modulus $g$ that is required to be composite. If $\phi(k_P)$ is cyclic and satisfies \eqref{eq:SC}, then $\mu_\phi(P)$ is squarefree and
\[
 \phi(k_P)\simeq A/\mu_\phi(P)A
             \simeq\bigoplus_{Q\mid\mu_\phi(P)} A/QA,
\]
where $Q$ runs over the prime divisors of $\mu_\phi(P)$. Thus in this case support at a single maximal ideal is equivalent to simplicity. The maximal ideal need not be $(P)$: for instance, $C(k_T)\simeq A/(T-1)A$ by Corollary~\ref{cor:carlitz}.
Simplicity itself is not necessary for \eqref{eq:SC}. Over $\F_2$, the same corollary gives $C(k_P)\simeq A/TA\oplus A/(T+1)A$ for $P=T^2+T+1$. Both summands have dimension one over $\F_2$, so the identity holds.
\end{remark}

\begin{proposition}[Local criterion]\label{prop:local}
For a monic squarefree composite $g$ of degree $n$, Definition~\ref{def:drinfeldcarmichael} is equivalent to \eqref{eq:mainlocal}. Equivalently, each $\mu_\phi(P)$ with $P\mid g$ is squarefree and every prime $Q\mid\mu_\phi(P)$ has degree dividing $n$.
\end{proposition}

\begin{proof}
Reduction commutes with all the additive polynomials defining the action. The Chinese remainder isomorphism therefore gives
\[
\phi(A/gA)\simeq\bigoplus_{P\mid g}\phi(k_P).
\]
The module has $\F_q$-dimension $n$, and the operator $U$ of Lemma~\ref{lem:U} is the direct sum of the corresponding operators on the summands. By Lemma~\ref{lem:U} the scalar identity is equivalent to $U^{q^n}=U$. Since $\Ann_A\phi(A/gA)=(\lcm_{P\mid g}\mu_\phi(P))$, this is equivalent to $\lcm_{P\mid g}\mu_\phi(P)\mid T^{q^n}-T$. Since $T^{q^n}-T$ is squarefree and its irreducible factors are precisely the primes whose degrees divide $n$, the preceding divisibility is equivalent to requiring each $\mu_\phi(P)$ to be squarefree and each of its prime factors to have degree dividing $n$. By the definition of the least common multiple, it is also equivalent to \eqref{eq:mainlocal}.
\end{proof}

\begin{proposition}\label{prop:primedegree}
If $n$ is a prime integer and $F_\phi(n)>0$, then $n\le q^{rq+1}$. In particular only finitely many prime integers $n$ occur as degrees.
\end{proposition}

\begin{proof}
Let $g$ be counted by $F_\phi(n)$. For each $P\mid g$ one has $\deg\mu_\phi(P)\le\dim_{\F_q}\phi(k_P)=\deg P<n$. Since $n$ is prime, Proposition~\ref{prop:local} shows that all prime factors of $\mu_\phi(P)$ are linear, so that $\mu_\phi(P)\mid T^q-T$; equivalently $\phi_{T^q-T}$ vanishes on $k_P$.

The operator $\phi_{T^q-T}=\phi_T^{q}-\phi_T\in A\{\tau\}$ has $\tau$-degree at most $rq$; its leading coefficient is the leading coefficient of $\phi_T^q$, which is nonzero. Consider its reduction modulo $P$.
\begin{claim}
$\deg P\le rq$.
\end{claim}
If the reduction $\beta_0+\beta_1\tau+\cdots+\beta_t\tau^t$ is nonzero with $t\le rq$, then $\sum_{j\le t}\beta_jx^{q^j}$ is a nonzero $\F_q$-linear polynomial over $k_P$ vanishing on all of $k_P$; as an ordinary polynomial it has $X$-degree $q^t\le q^{rq}$, so it has at most $q^{t}$ roots and hence $q^{\deg P}=\#k_P\le q^{t}\le q^{rq}$, which is the claim. If the reduction is zero, then $P$ divides every coefficient, in particular the constant coefficient $T^q-T$. Since every irreducible factor of $T^q-T$ has degree at most $q$, we obtain $\deg P\le q\le rq$. This proves the claim.

Consequently $n=\sum_{P\mid g}\deg P\le\sum_{d\le rq}d\,\pi_q(d)\le\sum_{d\le rq}q^d\le \frac{q^{rq+1}}{q-1}\le q^{rq+1}$, where the second inequality uses $\pi_q(d)\le q^d/d$.
\end{proof}

\subsection{An obstruction from torsion fields}\label{subsec:torsion}

\begin{lemma}\label{lem:sieve}
Let $S$ be a set of primes such that, for some $0<\delta<1$,
\[
\sum_{P\in S,\,\deg P\le x}q^{-\deg P}\ge \delta\log x-O(1).
\]
The number of monic squarefree polynomials of degree $n$ having no factor in $S$ is $O(q^n n^{-\delta})$.
\end{lemma}

\begin{proof}
Write $b_j$ for this count in degree $j$ divided by $q^j$, including $b_0=1$. The finite Euler product and $\pi_q(d)\le q^d/d$ show that
\[
\begin{aligned}
\sum_{j=0}^n b_j
&\le \prod_{P\notin S,\,\deg P\le n}(1+q^{-\deg P})\\
&\le \exp\Bigl(\sum_{P\notin S,\,\deg P\le n}q^{-\deg P}\Bigr)\\
&\ll n\exp\Bigl(-\sum_{P\in S,\,\deg P\le n}q^{-\deg P}\Bigr)
\ll n^{1-\delta}.
\end{aligned}
\]
Here we use $1+x\le e^x$ and $\sum_{\deg P\le n}q^{-\deg P}=\log n+O(1)$.
Marking a factor and weighting it by its degree counts each squarefree polynomial of degree $n$ with weight $n$. Dropping the coprimality condition on the remaining part gives
\[
nb_n\le\sum_{d=1}^n d\,\pi_q(d)q^{-d}b_{n-d}\le\sum_{j=0}^{n-1}b_j,
\]
using $d\pi_q(d)q^{-d}\le1$.
\end{proof}

\begin{theorem}\label{thm:torsion}
Fix a prime $Q$ and let $E=K(\phi[Q^2])$ be the splitting field of $\phi_{Q^2}(X)$, of degree $D$ over $K$. If $D>1$, then $F_\phi(n)\ll_{\phi,Q,q}q^n n^{-1/D}$. If $D=1$, only finitely many moduli occur.
\end{theorem}

\begin{proof}
The polynomial $\phi_{Q^2}(X)$ has derivative $Q^2\ne 0$ in $K$ and leading coefficient $L=a_r^{(q^{2r\deg Q}-1)/(q^r-1)}$, so it is separable over $K$ (the derivative of an additive polynomial $\sum c_iX^{q^i}$ is $c_0$, here $Q^2$). Exclude the finitely many primes dividing $Qa_r$ or ramifying in $E$.
\begin{claim}
At each remaining prime $P$, the reduction of $\phi_{Q^2}(X)/L$ is separable with the same number of roots, and $Q^2\mid\mu_\phi(P)$ whenever $P$ splits completely in $E$.
\end{claim}
At such $P$, $L$ is a unit modulo $P$, and the monic normalization $\phi_{Q^2}/L$ is integral at $P$ with derivative $Q^2/L\not\equiv 0\pmod P$; hence the reduction is separable of degree $q^{2r\deg Q}$ with no repeated roots. At a completely split prime $P$, all roots reduce to distinct elements of $k_P$. There are $q^{2r\deg Q}$ such roots, whereas at most $q^{r\deg Q}$ are killed by $Q$ (the roots of $\phi_Q$, again separable). A root killed by $Q^2$ but not $Q$ has annihilator $(Q^2)$: indeed its $Q$-multiple is a nonzero point killed by $Q$, so its annihilator is divisible by $Q$ and not by more than $Q^2$. Thus $Q^2\mid\mu_\phi(P)$, which excludes $P$ by Proposition~\ref{prop:local}.

Write $c=[E\cap\overline{\F}_q:\F_q]$. By the function field Chebotarev theorem \cite{MurtyScherk}, the number of unramified primes of degree $d$ that split completely in $E/K$ is
\[
\frac{c}{D}\frac{q^d}{d}+O_E(q^{d/2})\quad\text{if }c\mid d,
\qquad 0\quad\text{otherwise}.
\]
For $c\mid d$, Frobenius lies in the geometric Galois group, which has order $D/c$. Summing $q^{-d}$ over such primes with $d\le x$ gives
\[
 \frac{c}{D}\sum_{cm\le x}\frac1{cm}
 +O_E\Bigl(\sum_{d\le x}q^{-d/2}\Bigr)
 =\frac1D\log x+O_E(1).
\]
Removing finitely many primes dividing $Qa_r$ or ramifying in $E$ does not change the coefficient $1/D$. Lemma~\ref{lem:sieve} with $\delta=1/D$ proves the assertion for $D>1$.

If $D=1$, then every prime outside the finite exceptional set splits completely and is excluded by Proposition~\ref{prop:local}; since $g$ is squarefree, only finitely many moduli occur.
\end{proof}

We may use several torsion fields at once. For a prime $Q$ and $i=1,2$ put
\[
V_i(Q)=\phi[Q^i]\setminus\phi[Q^{i-1}],
\]
so that $V_i(Q)$ consists of the points of exact order $Q^i$.

\begin{proposition}\label{prop:torsionunion}
Let $\mathcal L$ be a nonempty finite set of primes. Put
\[
\begin{gathered}
 E=K\bigl(\phi[Q^2]:Q\in\mathcal L\bigr),\qquad G=\Gal(E/K),\\
 B_i(Q)=\bigl\{\sigma\in G:\sigma x=x\text{ for some }x\in V_i(Q)\bigr\}.
\end{gathered}
\]
For $n\ge1$ set
\[
 B(n)=\bigcup_{Q\in\mathcal L}B_2(Q)
 \ \cup\!\!\bigcup_{\substack{Q\in\mathcal L\\ \deg Q\nmid n}}\!\! B_1(Q),
 \qquad \delta_n=\frac{\# B(n)}{\# G}.
\]
Then
\[
 F_\phi(n)\ll_{\phi,q,\mathcal L}q^n n^{-\delta_n},\qquad
 \delta_n\ge\max_{Q\in\mathcal L}\frac1{[K(\phi[Q^2]):K]}.
\]
For all sufficiently large $n$ with $\delta_n=1$ we have $F_\phi(n)=0$.
\end{proposition}

\begin{proof}
Exclude the primes of $\mathcal L$, the primes of bad reduction and those ramified in $E$. At any remaining prime $P$, reduction preserves the order of every point in $V_i(Q)$ by the separability argument in Theorem~\ref{thm:torsion}. Write $\Frob_P$ for the Frobenius class in $G$. If a representative fixes such a point, reduction gives a point in $\phi(k_P)$ of order $Q^i$. Hence $Q^i\mid\mu_\phi(P)$. Proposition~\ref{prop:local} therefore excludes every $P$ with $\Frob_P\subseteq B(n)$: for $Q^2\mid\mu_\phi(P)$ the local annihilator is not squarefree, and for $Q\mid\mu_\phi(P)$ with $\deg Q\nmid n$ the degree condition fails.

Write $c=[E\cap\overline{\F}_q:\F_q]$ and let $G_d$ be the coset inducing the $q^d$-power map on the constants. For each of the finitely many conjugation-invariant sets $B=B(n)$, the Chebotarev theorem \cite{MurtyScherk} gives
\[
 \#\{P:\deg P=d,\ \Frob_P\subseteq B\}
 =\frac{c\,\#(B\cap G_d)}{\#G}\frac{q^d}{d}+O_E(q^{d/2}).
\]
On summing over all unramified primes with weight $q^{-d}$ up to $x$, each residue class modulo $c$ contributes $(\log x)/c+O_c(1)$, giving $\delta_n\log x+O_E(1)$. Removing the exceptional primes excluded at the outset changes this sum by $O_{\phi,q,\mathcal L}(1)$, uniformly in $n$. Apply Lemma~\ref{lem:sieve} if $\delta_n<1$. Otherwise only the finitely many exceptional primes remain. Finally, $B_2(Q)$ contains the kernel of restriction to $K(\phi[Q^2])$ for every $Q\in\mathcal L$, so that $\delta_n\ge1/[K(\phi[Q^2]):K]$.
\end{proof}

\section{A family of arbitrary rank}\label{sec:family}

In this section take
\begin{equation}\label{eq:family}
\phi_T=T+\D\tau^r,\qquad 0\ne\D\in A,\qquad r\ge 1.
\end{equation}
We need a description at primes of arbitrary degree, not just those of degree coprime to $r$.

\begin{lemma}[Cycle decomposition]\label{lem:cycle}
Suppose $P\nmid\D$, $d=\deg P$, $h=(r,d)$ and $m=d/h$. Let $\theta$ be a root of $P$ in $\overline{\F}_q$. For $0\le i<h$ put
\[
B_i(X)=\prod_{j=0}^{m-1}(X-\theta^{q^{i+jr}}),\qquad
c_i=\prod_{j=0}^{m-1}\D(\theta^{q^{i+jr}}).
\]
Then $B_i\in\F_{q^h}[X]$, $c_i\in\F_{q^h}^\times$, and the characteristic and minimal polynomials of the action of $T$ on $\phi(k_P)$ are respectively
\[
\prod_{i=0}^{h-1}(B_i-c_i),\qquad \lcm_{0\le i<h}(B_i-c_i).
\]
In particular if $(d,r)=1$, then $\mu_\phi(P)=P-N_{k_P/\F_q}(\D\bmod P)$. At a prime dividing $\D$ one has $\mu_\phi(P)=P$.
\end{lemma}

\begin{proof}
Use the $d$ embeddings of $k_P$ to identify $k_P\otimes_{\F_q}\overline{\F}_q$ with $\overline{\F}_q^d$. In these coordinates the operator $U$ acts by
\[
(Ux)_k=\theta^{q^k}x_k+\D(\theta^{q^k})x_{k+r},\qquad k\in\Z/d\Z,
\]
as follows from $\tau x=x^q\tau$ and the additivity of $x\mapsto x^{q^r}$. Translation by $r$ has $h$ cycles of length $m$.
\begin{claim}
Each cycle contributes a cyclic block whose characteristic polynomial is the corresponding $B_i-c_i$.
\end{claim}
On one cycle, the matrix of $XI-U$ is $X$ on the diagonal minus the diagonal entries $\theta^{q^{k}}$ and minus the weights $\D(\theta^{q^k})$ on the subdiagonal (the cycle being closed). Expanding the determinant gives $\det(XI-U)=\prod_j(X-\theta^{q^{i+jr}})-\prod_j\D(\theta^{q^{i+jr}})=B_i(X)-c_i$, also when $m=1$. Since no weight is zero, the first $m$ iterates of a coordinate vector reach a new coordinate at each step, with nonzero coefficient; hence the block is cyclic and the minimal polynomial on it is the same determinant.

The cycles are preserved by translation by $h$, i.e. by the Galois action of $x\mapsto x^{q^h}$ on the roots, proving the field assertions $B_i\in\F_{q^h}[X]$ and $c_i\in\F_{q^h}^\times$. Products and monic least common multiples give the two polynomials on the direct sum; both are unchanged by extending scalars. If $P\mid\D$, the action is ordinary multiplication by $T\bmod P$, whose minimal and characteristic polynomials are both $P$. The case $h=1$ gives the asserted norm formula.
\end{proof}

\begin{corollary}\label{cor:carlitz}
For the Carlitz module, $C(k_P)\simeq A/(P-1)A$. A squarefree composite $g$ of degree $n$ passes the scalar test for $C$ precisely when
\begin{equation}\label{eq:carlitz}
 P-1\mid T^{q^n}-T\qquad(P\mid g).
\end{equation}
For $a\in k_P$ the following are equivalent.
\begin{enumerate}[(1)]
\item $a$ generates $C(k_P)$.
\item $a\notin C_\lambda(k_P)$ for every prime $\lambda\mid P-1$.
\item $C_{(P-1)/\lambda}(a)\ne0$ for every prime $\lambda\mid P-1$.
\end{enumerate}
\end{corollary}

\begin{proof}
The single block in Lemma~\ref{lem:cycle} (with $r=1$, $\D=1$) has both polynomials equal to $P-1$. The module is cyclic with annihilator $(P-1)$, hence isomorphic to $A/(P-1)A$ (its cardinality is $q^{\deg P}=q^{\deg(P-1)}$). Proposition~\ref{prop:local} gives \eqref{eq:carlitz}. In $A/(P-1)A$ the maximal submodules are $\lambda A/(P-1)A$ for the primes $\lambda\mid P-1$. Each is the kernel of multiplication by $(P-1)/\lambda$, and $C_\lambda(k_P)$ is exactly $\lambda A/(P-1)A$ since the two-sided ideal generated by $\lambda$ in the cyclic module has that index. Hence (1)$\Leftrightarrow$(2)$\Leftrightarrow$(3).
\end{proof}

\begin{example}\label{ex:two}
Over $\F_2$, the polynomial $g=T(T^2+T+1)$ fails \eqref{eq:BHS} but passes \eqref{eq:carlitz}: the shifts are $T+1$ and $T(T+1)$. It fails Hsu's congruence since $T\nmid g-1$. In the opposite direction, $(T^3+T+1)(T^3+T^2+1)$ passes \eqref{eq:BHS}, but the two shifts are $T(T+1)^2$ and $T^2(T+1)$, respectively. Neither can divide a separable polynomial. More generally, primes $P\equiv1\pmod{Q^2}$ for any fixed prime $Q$ are forbidden; infinitely many exist by \cite[Theorem 4.8]{Rosen}.
\end{example}

We record the corresponding test for arbitrary powers of $P$. Write $d=\deg P$ and $C_P(Y)=\sum_{i=0}^d c_iY^{q^i}$. Since $C_P$ commutes with $C_T$,
\begin{equation}\label{eq:carlitzcoeff}
 c_0=P,\quad c_d=1,\qquad
 (T^{q^i}-T)c_i=c_{i-1}^q-c_{i-1}\quad(1\le i\le d).
\end{equation}
\begin{claim}
$\deg c_i=(d-i)q^i$, and $P\mid c_i$ for $1\le i<d$.
\end{claim}
The recursion gives $c_i\in A$ and, by induction on $i$, $(T^{q^i}-T)c_i\in P A$ with $P\nmid(T^{q^i}-T)$ unless $d\mid i$ (by coprimality of distinct primes), so $P\mid c_i$ for $1\le i<d$. The degree formula also follows by induction: $\deg(c_{i-1}^q-c_{i-1})=q\deg c_{i-1}$, and subtracting the degree $q^i$ of $T^{q^i}-T$ gives $\deg c_i=(d-i)q^i$. In particular $C_P(Y)\equiv Y^{q^d}\pmod P$.

\begin{proposition}\label{prop:powers}
Let $g$ be monic of degree $n\ge1$. Then $C(A/gA)$ satisfies \eqref{eq:SC} if and only if for every $P^e\Vert g$,
\[
 P-1\mid T^{q^n}-T,\qquad
 e\le 2+\mathbf 1_{q=2,\,\deg P=1},\qquad
 \deg P\mid n\quad\text{if }e\ge2.
\]
\end{proposition}

\begin{proof}
By the Chinese remainder theorem $C(A/gA)=\bigoplus_{P^e\Vert g}C(A/P^eA)$, and by Lemma~\ref{lem:U} the identity holds if and only if the least common multiple of the local minimal polynomials divides $T^{q^n}-T$. We compute $\mu_C(P^e)$, the minimal polynomial of $U$ on $C(A/P^eA)$.
\begin{claim}
(i) $\mu_C(P)=P-1$; (ii) $\mu_C(P^2)=P(P-1)$; (iii) $\mu_C(P^e)$ is divisible by $P^2$ for $e\ge4$, and for $e=3$ whenever $q\ge3$ or $\deg P\ge2$; (iv) $\mu_C(P^3)=P(P-1)$ when $q=2$ and $\deg P=1$.
\end{claim}
Part (i) is Corollary~\ref{cor:carlitz}. For (ii), the operator $U$ acts on the subquotient $PA/P^2A$ as multiplication by $T$ (since $(Py)^q=P^qy^q\equiv0\bmod P^2$) with minimal polynomial $P$, and the quotient $A/PA$ has minimal polynomial $P-1$. Since $P$ and $P-1$ are coprime, $\mu_C(P^2)=P(P-1)$.

For (iii), the action on $P^{e-2}A/P^eA\cong A/P^2A$ is multiplication by $T$ provided $q(e-2)\ge e$, which holds for $e\ge4$ and for $e=3$, $q\ge3$. The minimal polynomial of that subquotient is then $P^2$, hence $P^2\mid\mu_C(P^e)$. Similarly for $e=3$, $\deg P\ge2$, $q=2$: by the divisibility established before Proposition~\ref{prop:powers}, $P\mid c_i$ for all $1\le i<d$, so that $C_P(P)=P^2+\sum_{i\ge1}c_iP^{2^i}\equiv P^2\pmod{P^3}$ and $C_{P^2}(P)\equiv C_P(P^2)\equiv0\pmod{P^3}$ (as $c_0P^2=P^3$ and $c_iP^{2^{i+1}}\equiv0$). Hence the element $P\in C(A/P^3A)$ has annihilator $(P^2)$ and $P^2\mid\mu_C(P^3)$.

Finally, for (iv), suppose $q=2$ and $\deg P=1$. Since $A/PA=\F_2$, every $z\in A$ satisfies $z+z^2\in PA$. Hence
\[
 C_P(Pz)=P^2(z+z^2)\equiv0\pmod{P^3},
\]
so the scalar $P$ annihilates the submodule $PA/P^3A$. The nonzero element $P+P^3A$ has annihilator $(P)$, while the quotient $A/PA$ has minimal polynomial $P-1$. Applying $C_{P-1}$ maps the whole module into $PA/P^3A$, and applying $C_P$ then kills it. Since $P$ and $P-1$ are coprime and both occur, $\mu_C(P^3)=P(P-1)$.

By (i)--(iv), $\mu_C(P)=P-1$, while $\mu_C(P^e)=P(P-1)$ for $e=2$ and for the exceptional case $q=2$, $\deg P=1$, $e=3$; in all other cases with $e\ge3$, $P^2\mid\mu_C(P^e)$. In the remaining cases $P-1$ is a factor, and $P$ is a factor exactly when $e\ge2$. After imposing $P-1\mid T^{q^n}-T$, these minimal polynomials are squarefree. Lemma~\ref{lem:U} together with the divisibility criterion $Q\mid T^{q^n}-T\iff\deg Q\mid n$ gives the stated conditions.
\end{proof}

\subsection{An upper bound via local characteristic polynomials}\label{subsec:upperfamily}

The following sieve estimate will also be used in Section~\ref{sec:completion}.

\begin{lemma}\label{lem:blocksieve}
Let $\mathcal A$ be a finite set of cardinality $X$. Let $b$ be a prime power. For each prime $D$ of $\F_b[T]$ with $\deg D\le z$ let $\mathcal A_D\subseteq\mathcal A$ and
\[
 0\le\rho_D\le\min(1-\xi,Bb^{-\deg D}),\qquad \xi>0.
\]
For primes omitted from the sieve take $\mathcal A_D=\varnothing$ and $\rho_D=0$. For squarefree products $R$ of the primes of degree at most $z$ write
\[
 \#\bigcap_{D\mid R}\mathcal A_D=X\prod_{D\mid R}\rho_D+r_R,\qquad
 V(z)=\prod_{\deg D\le z}(1-\rho_D).
\]
There is an integer $K_0=K_0(B,\xi)$ such that, with $E=\sum_{\deg R\le(4K_0+6)z}|r_R|$,
\[
\tfrac12 XV(z)-E\le
\#\Bigl(\mathcal A\setminus\bigcup_{\deg D\le z}\mathcal A_D\Bigr)
\le 2XV(z)+E .
\]
\end{lemma}

\begin{proof}
Group the degrees in $(z2^{-j-1},z2^{-j}]$ for $j\ge0$, retaining only nonempty groups. Each sum of probabilities is bounded by a constant $B_1$ since $\pi_b(k)\le b^k/k$; the number of nonempty groups is $O(\log z)$ and the $j$-th group contributes at most $B$. For $x\in\mathcal A$ let $b_j$ count the $D$ in group $j$ with $x\in\mathcal A_D$. Put $t_j=2(K_0+j)$ and
\[
 U_j=\sum_{i=0}^{t_j}(-1)^i\binom{b_j}{i},\qquad
 D_j=\binom{b_j}{t_j+1},\qquad I_j=\mathbf 1_{b_j=0}.
\]
Then $0\le I_j\le U_j$ and $U_j-I_j\le D_j$. Indeed, since $t_j$ is even, $U_j=\binom{b_j-1}{t_j}$. For $1\le b_j\le t_j$ we have $U_j=I_j=D_j=0$, while for $b_j\ge t_j+1$ we have $D_j/U_j=b_j/(t_j+1)\ge1$. A telescoping product gives
\[
\prod U_j-\sum_jD_j\prod_{i\ne j}U_i\le\prod I_j\le\prod U_j.
\]
All coefficients in either expansion have absolute value at most one, since each correction term selects $t_j+1$ primes from a single group $j$ and at most $t_i$ from every other group $i$. The total degree is at most $\sum_j(t_j+1)z2^{-j}=(4K_0+6)z$.

Now take independent events of probabilities $\rho_D$. Then
\[
 v_j=\mathbb E I_j\ge e^{-B_1/\xi},\qquad
 \mathbb E D_j\le\frac{B_1^{t_j+1}}{(t_j+1)!},\qquad
 \sigma=\sum_j\frac{\mathbb E D_j}{v_j}=o_{K_0\to\infty}(1)
\]
uniformly in $z$. Since $v_j\le\mathbb E U_j\le v_j+\mathbb E D_j$, we have $V(z)\le\mathbb E\prod_j U_j\le e^\sigma V(z)$ and $\sum_j\mathbb E(D_j\prod_{i\ne j}U_i)\le\sigma e^\sigma V(z)$. Choose $K_0$ with $e^\sigma\le2$ and $\sigma e^\sigma\le1/2$. Summing over $\mathcal A$ in place of taking $X$ times the expectation introduces an error of at most $E$ in each expansion.
\end{proof}

\begin{lemma}\label{lem:listbound}
Under the hypotheses of Lemma~\ref{lem:patterns}, suppose further that for each $P\in\PP_n\setminus\EE$,
\begin{equation}\label{eq:shiftprime}
 H_P+c_P\ \text{is irreducible over }\F_{q^{h_P}}
 \quad\text{for some }c_P\in\F_{q^{h_P}}^\times.
\end{equation}
For fixed $J\ge1$ the number of monic squarefree $g$ of degree $n$ supported on $\PP_n$, satisfying \eqref{eq:patterns} and having
\[
 \#\{P:P\mid g\}=a,\qquad t(g)=t,
\]
is $O_J(q^n/n^{t+a})$.
\end{lemma}

\begin{proof}
Fix one of the finitely many lists following Lemma~\ref{lem:patterns}. For one $P$ of degree $d$ put $h=h_P$, $b=q^h$ and write
\[
 H_P=Q_1\cdots Q_l,\qquad k_i=\deg Q_i,\qquad
 k_i\gg_J n,\quad h\sum_{i=1}^l k_i=d.
\]
\begin{claim}
The number of primes $P$ of degree $d$ attached to this list is $\ll_J q^d/n^{l+1}$.
\end{claim}
Choose $Q_1,\ldots,Q_{l-1}$ in at most $\prod_{i<l} b^{k_i}/k_i$ ways (by the prime polynomial theorem in $\F_b[T]$, each $Q_i$ being irreducible of degree $k_i$). Put $R=Q_1\cdots Q_{l-1}$, taking $R=1$ if $l=1$. For fixed $c_P$ the last factor $Q$ has degree $k=k_l$ and both $Q$ and $RQ+c_P$ must be irreducible. Sieve all monic $Q$ of degree $k$ up to $z=\lfloor\eta k\rfloor$, where $\eta>0$ is small enough that $z<\min_i k_i$ and $(4K_0+6)z\le k$. For each prime $D$ of degree at most $z$ exclude the classes $0,-c_P/R$ modulo $D$. They are distinct since $c_P\ne0$ and $R\ne0$. If $b=2$, then $c_P=1$ and $R(0)=1$ (each $Q_i$ is monic irreducible of degree $\ge2$). Every monic $Q$ of degree $k\ge2$ satisfies $Q\equiv0$ or $1\pmod T$. In the first case $T\mid Q$, and in the second $T\mid RQ+c_P$; hence the count is $0$ and the claim holds trivially. Otherwise use Lemma~\ref{lem:blocksieve} with $\rho_D=2b^{-\deg D}$ (here $b>2$ so $\rho_D\le 2b^{-1}<1$ and we may take $\xi$ accordingly). The Chinese remainder theorem gives $E=0$, and the prime polynomial theorem gives $\log V(z)=-2\log z+O_b(1)$. There are thus $O_b(b^k/k^2)$ choices for $Q$, and the claim follows from $k^2\prod_{i<l}k_i=k\prod_i k_i\gg_J n^{l+1}$ and $b^{\sum_i k_i}=b^{\deg H_P}=q^d$: there are at most $b-1$ choices for $c_P$ and at most $C_0$ primes for each pair $(h,H_P)$.

Write $g=P_1\cdots P_a$ and put $d_i=\deg P_i$ and $l_i=\Omega(H_{P_i})$. Multiplication over the $a$ primes of $g$ gives $\sum_i d_i=n$ and $\sum_i l_i=t$, hence $\prod_iq^{d_i}=q^n$ and $\prod_in^{-(l_i+1)}=n^{-(t+a)}$, proving the lemma.
\end{proof}

\begin{proposition}\label{prop:upperfamily}
For fixed $\phi$ in \eqref{eq:family} we have
\[
 F_\phi(n)\ll_{\phi,q}q^n/n^4 .
\]
In rank one, if the least prime factor of $n$ is fixed and equal to $\ell$, then
\[
 F_\phi(n)\ll_{\phi,q,\ell} q^n/n^{\ell+2}.
\]
For every fixed nonconstant $u$ and each integer $J\ge1$,
\[
 F_\phi(n;u)\ll_{\phi,q,u,J}q^n/n^J .
\]
The last estimate holds also for $u=1$ when $q=2$ and $r=1$.
\end{proposition}

\begin{proof}
Take
\[
 \PP_n=\{P:\deg P<n,\ \mu_\phi(P)\mid T^{q^n}-T\},
 \qquad \EE=\{P:P\mid\D\}.
\]
For $P\in\PP_n\setminus\EE$ of degree $d$ choose a root $\theta$ and take
\[
 h_P=(r,d),\qquad H_P=B_0-c_0
\]
in Lemma~\ref{lem:cycle}. Then $h_P\deg H_P=d$ and $H_P\mid\mu_\phi(P)$ over $\F_{q^{h_P}}$. All roots of $H_P$ lie in $\F_{q^n}$ by \eqref{eq:mainlocal}, so their degrees over $\F_{q^{h_P}}$ divide $n$. The $q^r$-orbit of $\theta$ is its $q^{h_P}$-orbit, so $B_0$ is irreducible over $\F_{q^{h_P}}$, and the product of its $h_P$ conjugates under the Frobenius action on coefficients is $P$. Given $(h_P,H_P)$ there are at most $q^r-1$ choices for $c_0$, hence for $P$. Thus the hypotheses of Lemma~\ref{lem:patterns} hold with $r_0=r$, $b_0=1$, $C_0=q^r-1$, and \eqref{eq:shiftprime} holds with $c_P=c_0$.

By Lemma~\ref{lem:patterns}, after excluding $O_J(q^n/n^J)$ polynomials, every remaining $f$ satisfies \eqref{eq:patterns} and $S(f)=0$. Moreover, every $f$ with $S(f)\ge\eta_Jn$ belongs to the excluded set.
\begin{claim}
For fixed nonconstant $u$ and all sufficiently large $n$, no polynomial $g$ counted by $F_\phi(n;u)$ satisfies $S(g)=0$.
\end{claim}
Fix a prime divisor $P_0$ of $u$, and suppose that $n$ is large. Every such $g$ is supported on $\PP_n$ and divisible by $u$; in particular, $P_0\mid g$. For $P_0\notin\EE$ we have $h_{P_0}\le r$ and $\deg H_{P_0}=\deg P_0/h_{P_0}\le d_0$ with $d_0=\deg P_0$ fixed, so every irreducible factor of $H_{P_0}$ has degree at most $d_0<n^{3/4}$, whence $s_{P_0}=\deg P_0$; and for $P_0\in\EE$ by definition $s_{P_0}=\deg P_0$. In both cases $S(g)\ge d_0>0$, which proves the claim. Thus every $g$ counted by $F_\phi(n;u)$ belongs to the exceptional set of Lemma~\ref{lem:patterns}, whose size is $O_J(q^n/n^J)$.

The same argument gives the remaining case. Suppose $q=2$, $r=1$, and let $P\mid g$. If $P\in\EE$, then $s_P=\deg P\ge1$. If $P\notin\EE$ and $\deg P=1$, then $\deg H_P\le1$, so again $s_P\ge1$ for large $n$. Finally, if $P\notin\EE$ and $\deg P>1$, then $H_P=B_0-c_0=B_0-1$ since $N_{k_P/\F_q}(\D)=1$ for $q=2$. In this case $P(0)=1$, so $T\mid H_P$ and $s_P\ge1$. Hence $S(g)\ge1$, and again $g$ belongs to the exceptional set.

This proves the third and fourth assertions. For the first, take $J=4$: a polynomial $g$ counted by $F_\phi(n)$ and satisfying \eqref{eq:patterns} is squarefree composite, so $t(g)\ge a\ge2$; with $t(g)\le 2J$ the sum over the finitely many pairs $(a,t)$ with $t\le2J$, $a\le t$ of Lemma~\ref{lem:listbound} gives $\ll_J q^n/n^4$. For the second, $r=1$ implies that $H_P=P-N_{k_P/\F_q}(\D\bmod P)$ has all its factor degrees proper divisors of $n$, hence at most $n/\ell$; since $\sum_{Q\mid H_P}\deg Q=\deg P$ we get $t(g)=\sum_{P\mid g}\Omega(H_P)\ge\sum_{P\mid g}\deg P/(n/\ell)=\ell$, so $t+a\ge\ell+2$, and we take $J=\ell+2$.
\end{proof}

\section{Completion with prescribed factors}\label{sec:completion}

Let $J_\phi(n;u)$ count those polynomials counted by $F_\phi(n;u)$ that also satisfy \eqref{eq:BHS}. For $P$ with squarefree $\mu_\phi(P)$ put
\[
 D(P)=\{\deg Q:Q\mid\mu_\phi(P),\ Q\text{ prime}\}.
\]
The distinct integers in $D(P)$ have sum at most $\deg P$. We first give a sufficient condition for completion without assuming \eqref{eq:family}.

\begin{theorem}[Two-degree completion]\label{thm:twodegree}
Fix a monic squarefree admissible $u$ and a positive integer $m_0$. Let $(d_i,e_i)$ be a sequence of pairs of positive integers with
\[
 d_i\to\infty,\qquad d_i<e_i\le2d_i,\qquad (d_i,e_i)=1.
\]
For each $i$ write $(d,e)=(d_i,e_i)$. For $s=d,e$ let $\PP_s$ be a set of primes $P$ of degree $s$ with $\mu_\phi(P)$ squarefree. To each $P\in\PP_s$ attach a finite set $D_P$ of positive integers containing $D(P)\cup\{s\}$.
Among the polynomials $g$ counted by $J_\phi(n;u)$, let $J_i^*(n)$ count those for which every prime divisor of $g/u$ belongs to $\PP_d\cup\PP_e$ and
\[
 j\mid n\qquad(P\mid g/u,\ j\in D_P).
\]
\begin{enumerate}[(1)]
\item Take $D_P=D(P)\cup\{s\}$ for $P\in\PP_s$. If $\#\PP_s\ge q^{s-o(s)}$ for both $s=d,e$ as $i\to\infty$, then along a subsequence there are degrees $n=n_i\to\infty$ divisible by $m_0$ for which
\[
 J_\phi(n;u)\ge J_i^*(n)\ge q^{\,n-o(n)}.
\]
\item Suppose that there are fixed positive constants $B,C,C_1$ such that for both $s=d,e$ along this sequence we have
\[
 \#\PP_s\ge q^s/s^C,\qquad
 D_P\subseteq[1,C_1s]\cap\Z,\quad
 \#D_P\le B\quad(P\in\PP_s).
\]
Then along a subsequence there are degrees $n=n_i\to\infty$ divisible by $m_0$ for which
\[
 J_\phi(n;u)\ge J_i^*(n)\ge q^{\,n-O(n^{1-\delta})},
 \qquad \delta=\frac1{4B+6}.
\]
\end{enumerate}
\end{theorem}

\begin{proof}
Take $d>\deg u$. Since $\#D(P)\le\sqrt{2\deg P}$ (the distinct elements of $D(P)$ have sum at most $\deg P$), there are at most $(s+1)^{2+\sqrt{2s}}=q^{o(s)}$ choices for $D_P=D(P)\cup\{s\}$ in (1), and $O_{B,C_1}(s^B)$ choices in (2). The pigeonhole principle gives $N_s$ primes with one common set $D_s$, where
\[
 N_s\ge q^{s-o(s)}\ \text{in (1)},\qquad
 N_s\ge q^s/s^{C'}\ \text{in (2)}
\]
for a fixed $C'=C+C_1B+1$.

Let $L_0$ be a fixed common multiple of $m_0$, the degrees of the primes dividing $u$ and all the integers in $D(P)$ for $P\mid u$. Put
\[
 L=\lcm\bigl(\{L_0\}\cup D_d\cup D_e\bigr),\qquad
 n=L\lceil X/L\rceil,\qquad
 X=\begin{cases}
 \exp(d^{3/4})&\text{in (1)},\\
 d^{2B+3}&\text{in (2)}.
 \end{cases}
\]
Bounding $L$ by the product gives $\log L=O_{L_0}(\sqrt d\log d)$ in (1) (the two sets have $O(\sqrt d)$ elements in total, each at most $2d$) and $L\ll_{L_0,B,C_1}d^{2B}$ in (2) (a least common multiple of at most $2B$ integers each $\le 2C_1d$). Thus $n\sim X$.

Since $(d,e)=1$, there is $0\le b\le d-1$ with $be\equiv n-\deg u\pmod d$; put $a=(n-\deg u-be)/d$. Replacing $b$ by $d$ if $b=0$ (which is legitimate since $de\equiv0\pmod d$ in that case) we may assume $1\le b\le d$. For large $d$, $n>\deg u+de$ (in (2) because $n\sim d^{2B+3}$ and $de\le2d^2$; in (1) because $n\sim e^{d^{3/4}}$), so $1\le a\le n/d$; also $a\le N_d$ and $b\le d\le N_e$ for large $d$ in both cases. Multiply $u$ by any $a$ distinct primes of the first set and any $b$ distinct primes of the second. For each new prime $P$ of degree $s$ we have $D_P=D_s$, so every member of $D_P$ divides $L$, hence $n$. For $P\mid u$ the required divisibilities follow from the choice of $L_0$, and $\mu_\phi(P)$ is squarefree because $u$ is admissible. Thus, by \eqref{eq:BHS} and Proposition~\ref{prop:local}, all these products are counted by $J_i^*(n)$.

Unique factorization gives $\binom{N_d}{a}\binom{N_e}{b}$ (distinct) products. By $\binom Nk\ge(N/k)^k$ their number has logarithm to base $q$ at least
\[
 a\log_q N_d+b\log_q N_e-(a+b)\log_q n .
\]
Since $a+b\le2n/d$ (as $a\le n/d$ and $b\le d\le n/d$ for large $d$), this is $n-o(n)$ in (1) (where $\log_q n=d^{3/4}=o(d)$) and at least
\[
 n-\deg u-O((a+b)\log d)=n-O(n\log d/d)=n-O(n^{1-\delta})
\]
in (2), because $n\sim d^{2B+3}$ and $\delta=1/(4B+6)$ gives $n\log d/d\ll n^{1-\delta}$ for large $d$. This proves both assertions (the inequality $J_\phi\ge J_i^*$ is immediate from the definitions).
\end{proof}

\begin{lemma}\label{lem:lando}
For each fixed $q$ and each nonempty subset $S\subseteq\F_q^\times$, the proportion of degree-$s$ primes $P$ for which $P-c$ is squarefree for every $c\in S$ tends, as $s\to\infty$, to
\[
\prod_Q\left(1-\frac{\#S}{q^{2\deg Q}-q^{\deg Q}}\right)>0.
\]
\end{lemma}

\begin{proof}
Apply Lando's squarefree-value theorem \cite[Theorem 1]{Lando} to $f(X)=\prod_{c\in S}(X-c)$ in $A[X]$. The shifts $P-c$ for distinct $c\in S$ differ by nonzero constants, hence are pairwise coprime, so $f(P)$ is squarefree if and only if each $P-c$ is squarefree. For each prime $Q$ of degree $j$, the classes $x\equiv c\bmod Q^2$, $c\in S$, are units modulo $Q^2$ and pairwise distinct (the constant shifts $c-c'\in\F_q^\times$ are invertible modulo $Q$). Since primes $P$ avoid $Q$ and are equidistributed among the $q^{2j}-q^j$ units of $A/Q^2A$, the excluded proportion is $\#S/(q^{2j}-q^j)$, and the local factors multiply to the stated product. Every Euler factor is positive because $\#S\le q-1<q^{2j}-q^j$, and the product converges absolutely by $\pi_q(j)\le q^j/j$.
\end{proof}

For the quantitative part of Theorem~\ref{thm:twodegree} we also bound the number of factors of each shift.

\begin{lemma}\label{lem:shifts}
Put $L=T^q-T$. There exist $\eta>0$ and $M_{\max}$ depending only on $q$ with the following property. For $b_0\in\F_q^\times$, $b_1\in\F_q$ and all sufficiently large $s$, there are $\gg_q q^s/s^q$ primes $P$ satisfying
\[
 \deg P=s,\qquad [T^{s-1}]P=b_1,\qquad P\equiv b_0+L\pmod{L^2}
\]
and the following two conditions for every $c\in\F_q$.
\begin{enumerate}[(1)]
\item $P-c$ is squarefree and $\Omega(P-c)\le M_{\max}$,
\item $Q\mid P-c$ implies $\deg Q=1$ or $\deg Q>\eta s$ for each prime $Q$.
\end{enumerate}
\end{lemma}

\begin{proof}
For a monic $F$ with $\deg F<s$ put $\Phi(F)=\#(A/FA)^\times$. For $(a,F)=1$ we have
\begin{equation}\label{eq:hayes}
\begin{split}
 &\#\{P:\deg P=s,\ P\equiv a\pmod F,\ [T^{s-1}]P=b_1\}\\
 &\hspace{18mm}=\frac{q^{s-1}}{s\Phi(F)}
 +O_q\left(\frac{(1+\deg F)q^{s/2}}s\right).
\end{split}
\end{equation}
Indeed, use character orthogonality for Hayes characters of length one modulo $F$. The number of characters is $\Phi(F)$, the principal character gives $q^s+O(\deg F)$ (the constraint $[T^{s-1}]P=b_1$ divides the count by $q$), and for a nonprincipal character the $L$-polynomial has degree at most $\deg F$ and its inverse roots have absolute value at most $\sqrt q$ by \cite[\S3.1, Lemma 3.1]{Gorodetsky}. Taking the logarithmic derivative bounds the corresponding degree-$s$ sum with von Mangoldt weights by $(\deg F)q^{s/2}$, and proper prime powers contribute $O_q(q^{s/2})$. Divide by $s$ and average over the $q\Phi(F)$ characters.

Take the primes in the prescribed class modulo $L^2$ with $[T^{s-1}]P=b_1$. By $P\equiv b_0+L\bmod L^2$ we have $P\equiv b_0\bmod Q$ for every linear prime $Q$, so each $P-c$ with $c\ne b_0$ is a unit at all linear primes, while $v_Q(P-b_0)=1$ for every linear $Q$ (since $P-b_0\equiv L\pmod{L^2}$ and $L$ is squarefree). Thus the linear primes cause no repeated factor. If $b_0\ne1$, then in particular $P-1$ has no linear factor. At nonlinear primes $D$ of degree at most $z=\lfloor\eta s\rfloor$ exclude the $q-1$ nonzero constant classes modulo $D$ (primes are units, so only these classes occur). In Lemma~\ref{lem:blocksieve} take $B=q$, $\xi=1/2$ and
\[
 \rho_D=\frac{q-1}{q^{\deg D}-1}\le q^{1-\deg D}\le\frac12.
\]
By the prime polynomial theorem, $\log V(z)=-(q-1)\log z+O_q(1)$. With $K_0=K_0(q,1/2)$, fix $\eta>0$ so that $(4K_0+6)\eta\le1/8$; this same pair $(K_0,\eta)$ also applies in the proof of Theorem~\ref{thm:short}. Each squarefree product $R$ in the error sum gives $(q-1)^{\omega(R)}\le q^{\deg R}$ unit classes modulo $L^2R$, where $\omega(R)$ counts its prime factors. In \eqref{eq:hayes} the main terms therefore multiply by $\prod_{D\mid R}\rho_D$. Including the error for $L^2$ itself, we obtain
\[
 E\ll_q q^{s/2}\sum_{j\le s/8}q^{2j}\ll_q q^{3s/4}.
\]
Since $X\asymp_q q^s/s$, Lemma~\ref{lem:blocksieve} leaves $\gg_q q^s/s^q$ primes.
For each $c\in\F_q^\times$, including $c=b_0$, the number of monic polynomials discarded on account of a square $D^2\mid P-c$ with $\deg D>z$ is at most
\[
 \sum_{z<k\le s/2}\pi_q(k)q^{s-2k}\ll_q q^{s-z}.
\]
The remaining shifts have at most $q$ linear factors and at most $1/\eta$ nonlinear factors, since the nonlinear factors have degree exceeding $\eta s$. We may take $M_{\max}=q+\lceil1/\eta\rceil$. The shift $P$ itself is squarefree because $P$ is prime.
\end{proof}

\begin{proof}[Proof of Theorem~\ref{thm:main}]
The general bound follows from Theorem~\ref{thm:torsion} as in the introduction, and (1) follows from Proposition~\ref{prop:upperfamily}. Necessity in (2) follows from Proposition~\ref{prop:local}, and admissibility of $u$ is preserved under the completions constructed below because $\mu_\psi(P)$ is squarefree for every new prime $P$ and every $\psi\in\mathcal F$. It suffices to prove (3), since the lower bound in (2) follows on taking $\mathcal F=\{\phi\}$ and $\mathcal R=\{r\}$.

Let $\mathcal R$ be the given finite set of ranks and put $l=\lcm_{r\in\mathcal R}r$. Take $d=kl+1$ and $e=d+l$. For large $k$ these are coprime (a common divisor divides $l$ and $d\equiv1\pmod l$), $e\le2d$, and both degrees are prime to every $r\in\mathcal R$ by the choice of $l$. For $s=d,e$ take the primes supplied by Lemma~\ref{lem:shifts}. By Lemma~\ref{lem:cycle}, for every module in the collection the local annihilator is $P-c$ for some $c\in\F_q$, including $c=0$ when $P\mid\D$. Put
\[
 \widetilde D(P)=\bigcup_{c\in\F_q}\{\deg Q:Q\mid P-c,\ Q\text{ prime}\}.
\]
Write $D_\psi(P)$ for the set $D(P)$ attached to $\psi$. Then $\widetilde D(P)$ has at most $qM_{\max}$ elements and contains $D_\psi(P)\cup\{s\}$ for every $\psi\in\mathcal F$, and it does not depend on $\psi$; hence the constants in the resulting bound depend on $q,\mathcal R,u$ only. For $P\mid u$ all the required degrees are at most $\deg P$, since $\deg\mu_\psi(P)\le\deg P$. We may therefore take $(\deg u)!$ both as the prescribed divisor $m_0$ of $n$ and as $L_0$ in the proof of Theorem~\ref{thm:twodegree}.
By Lemma~\ref{lem:shifts} there are at least $q^s/s^{q+1}$ such primes for all sufficiently large $s$. Apply Theorem~\ref{thm:twodegree}(2) to any one member of $\mathcal F$ with $D_P=\widetilde D(P)$, $B=qM_{\max}$, $C=q+1$ and $C_1=1$. This gives $\delta=1/(4qM_{\max}+6)$. Both the sequence of degrees and the implied constant can be chosen in terms of $q$, $\mathcal R$ and $u$ alone. By Proposition~\ref{prop:local} each product works for every member of $\mathcal F$.
\end{proof}

\begin{corollary}\label{cor:intersection}
For $\phi$ as in \eqref{eq:family} and admissible $u$ we have
\[
 J_\phi(n;u)\ll_{\phi,q}q^n/n^4,\qquad
 \limsup_{n\to\infty}J_\phi(n;u)^{1/n}=q.
\]
For nonconstant $u$ the upper bound is $O_{\phi,q,u,J}(q^n/n^J)$ for each fixed $J\ge1$. A prime $P$ divides some polynomial counted by $J_C(n;1)$ for some $n$ if and only if $P-1$ is squarefree. The limiting proportion of such primes in degree $s$, as $s\to\infty$, is
\[
 \prod_Q\left(1-\frac1{q^{2\deg Q}-q^{\deg Q}}\right).
\]
\end{corollary}

\begin{proof}
Use Theorem~\ref{thm:main} together with the upper bounds of Proposition~\ref{prop:upperfamily} for $\phi$ in the family, and $J_\phi\le F_\phi$ for the upper bounds. For the last assertion apply Theorem~\ref{thm:main} with $u=P$, Corollary~\ref{cor:carlitz} and Lemma~\ref{lem:lando} with $S=\{1\}$.
\end{proof}

\begin{remark}\label{rem:lower}
The loss in the exponent in Theorem~\ref{thm:main} is $O(n^{1-\delta})$ along the constructed degrees. A lower bound $q^n/n^A$ would require a loss of order $\log n$. For nonconstant $u$ the last upper bound excludes this for every fixed $A$.
\end{remark}

\subsection{The Carlitz count and pairs of primes}\label{subsec:pairs}

Put
\[
 \mathcal T_q(d)=\#\{P:\deg P=d,\ P-1\text{ prime}\},\qquad
 \mathfrak S_q(1)=\prod_Q\frac{1-2q^{-\deg Q}}{(1-q^{-\deg Q})^2}.
\]

\begin{proposition}\label{prop:pairs}
Let $H(n)=F_C(n)$ or $J_C(n;1)$. Then
\begin{equation}\label{eq:pairs}
 H(n)=
 \begin{cases}
 \displaystyle\binom{\mathcal T_q(n/2)}2+O_q(q^n/n^5)&(2\mid n),\\[4pt]
 O_q(q^n/n^5)&(2\nmid n).
 \end{cases}
\end{equation}
For $q=2$, $H(n)\ll_J q^n/n^J$ for every fixed $J\ge1$. If $p$ is odd and $q>685090p^2$, then
\begin{equation}\label{eq:evenmain}
 H(n)\sim 8\mathfrak S_q(1)^2\frac{q^n}{n^4}
 \qquad(n\to\infty,\ 2\mid n).
\end{equation}
\end{proposition}

\begin{proof}
Take $J=5$ in Lemmas~\ref{lem:patterns} and \ref{lem:listbound}, with $h_P=1$ and $H_P=P-1$. Since $t\ge a\ge2$, the only possibility with $t+a<5$ is $t=a=2$. Thus $g=P_1P_2$ and both $P_i-1$ are prime, so that $P_i-1$ is irreducible of degree $\deg P_i$ and $\deg P_i\mid n$, $\deg P_1+\deg P_2=n$. Since each $\deg P_i<n$ divides $n$, the integers $v_i=n/\deg P_i$ are at least $2$. The identity $1/v_1+1/v_2=1$ then forces $v_1=v_2=2$, hence $\deg P_1=\deg P_2=n/2$. Conversely, each unordered pair of distinct primes counted by $\mathcal T_q(n/2)$ gives a product satisfying both \eqref{eq:BHS} and \eqref{eq:carlitz}, and these are all the pairs since $P-1$ prime forces $\deg(P-1)=\deg P$. This proves \eqref{eq:pairs}. The assertion for $q=2$ follows from Proposition~\ref{prop:upperfamily}. In the stated odd characteristic range, Sawin and Shusterman \cite[Theorem 1.1]{SawinShusterman} with shift $-1$ give
\[
 \mathcal T_q(d)\sim\mathfrak S_q(1)q^d/d^2.
\]
Substituting $d=n/2$ in \eqref{eq:pairs} gives $\mathcal T_q(d)^2/2\sim \mathfrak S_q(1)^2 q^{2d}/(2d^4)$ and hence the factor $2^4/2=8$ in \eqref{eq:evenmain}.
\end{proof}

A polynomial loss can also be described in terms of factorizations of $P-1$ having several factors. For positive integers $a_1,\ldots,a_t$ put $L=\sum_i a_i$ and let $\mathcal T_q(m;a_1,\ldots,a_t)$ count the primes $P$ with
\[
 P-1=Q_1\cdots Q_t,\qquad Q_i\ \text{distinct primes},\qquad
 \deg Q_i=a_i m.
\]

\begin{corollary}\label{cor:equiv}
For fixed $q$ the following are equivalent.
\begin{enumerate}[(1)]
\item $F_C(n)\ge q^n/n^{A_0}$ for some $A_0$ and infinitely many $n$.
\item $J_C(n;1)\ge q^n/n^{A_1}$ for some $A_1$ and infinitely many $n$.
\item For some fixed $a_1,\ldots,a_t$ and $B$,
\[
 \mathcal T_q(m;a_1,\ldots,a_t)\ge q^{Lm}/m^B
 \quad\text{for infinitely many }m .
\]
\end{enumerate}
\end{corollary}

\begin{proof}
Suppose (1) holds. Take an integer $J>A_0+1$ in Lemma~\ref{lem:patterns} with $h_P=1$ and $H_P=P-1$. One fixed list of denominators $v_i$ and one grouping account for $\gg q^n/n^{A_0}$ products along a subsequence. Write $v=\lcm_i v_i$ and $m=n/v$. In one group the degrees are $a_i m$ with $a_i=v/v_i$. For each possible prime in this group the remaining monic factor has at most $q^{n-Lm}$ choices. This gives (3), on increasing the exponent if necessary.

Given (3), choose a fixed common multiple $b\ge2$ of the $a_i$. The product of any $b$ distinct such primes has degree $n=bLm$, divisible by $Lm$ and every $a_i m$. Thus
\[
 J_C(bLm;1)\ge\binom{\mathcal T_q(m;a_1,\ldots,a_t)}b
 \gg_b q^{bLm}/m^{bB}.
\]
This gives (2), which implies (1) because $J_C\le F_C$.
\end{proof}

\begin{remark}\label{rem:primepairs}
For $q>2$ the product $\mathfrak S_q(1)$ is positive. In particular, \eqref{eq:pairs} gives
\[
 \mathcal T_q(d)\gg_q q^d/d^2\quad\Longrightarrow\quad
 J_C(2d;1)\asymp_q F_C(2d)\asymp_q q^{2d}/d^4 .
\]
By Proposition~\ref{prop:pairs}, this holds whenever $p$ is odd and $q>685090p^2$, so (1) and (2) of Corollary~\ref{cor:equiv} hold in that range.
\end{remark}

\subsection{Polynomials universal for rank-one Drinfeld modules}

The scalar notion is flexible enough to admit polynomials that work simultaneously for all rank-one Drinfeld modules.

\begin{proposition}\label{prop:rank1universal}
Let $U_1(n)$ count the monic squarefree composite $g$ of degree $n$ for which \eqref{eq:SC} holds on $\phi(A/gA)$ for every rank-one integral Drinfeld module. Each such $g$ satisfies \eqref{eq:BHS}. For every fixed $J\ge1$,
\[
 U_1(n)\ll_{q,J}q^n/n^J.
\]
For infinitely many $n$ we have $U_1(n)\ge q^{\,n-O_q(n^{1-\delta})}$, with $\delta$ as in Theorem~\ref{thm:main}.
\end{proposition}

\begin{proof}
For $\phi_T=T+a\tau$, Lemma~\ref{lem:cycle} gives $\mu_\phi(P)=P-\rho_a(P)$, where $\rho_a(P)=N_{k_P/\F_q}(a\bmod P)$. The norm maps $k_P^\times$ onto $\F_q^\times$, and $a=P$ gives zero. Thus the condition is precisely
\begin{equation}\label{eq:rank1univ}
 P-c\mid T^{q^n}-T\qquad(P\mid g,\ c\in\F_q).
\end{equation}
Taking $c=0$ gives \eqref{eq:BHS}. The lower bound follows from Theorem~\ref{thm:main}(3) with $\mathcal R=\{1\}$ and $u=1$.
For the upper bound apply Lemma~\ref{lem:patterns} with $h_P=b_0=1$, treating the finitely many linear primes as the exceptional set $\EE$. For each nonlinear $P$ use $H_P=P-P(0)$, which is monic of degree $\deg P$ and has factor degrees dividing $n$ by \eqref{eq:rank1univ}. For a given $H_P$ there are at most $q-1$ choices for $P$, since $P=H_P+P(0)$ and $P(0)\ne0$ for nonlinear irreducible $P$; hence $C_0=q-1$ and $r_0=b_0=1$. Since $T\mid H_P$, any $g$ with a nonlinear prime divisor violates the degree bound in \eqref{eq:patterns} once $n>V_J$. If all prime divisors of $g$ are linear, then $S(g)>0$, so $g$ is also excluded from the nonexceptional set in Lemma~\ref{lem:patterns}. Hence every $g$ counted by $U_1(n)$ is exceptional for sufficiently large $n$, giving $O(q^n/n^J)$. This proves the estimate for every $J$.
\end{proof}

\begin{remark}
By contrast, Lucas \cite[Theorem 38]{Lucas} proves that no composite polynomial is Carmichael for all Drinfeld modules simultaneously under his congruence. In the scalar setting, the rank-one case admits universal moduli because $\mu_\phi(P)=P-\rho_a(P)$ with $\rho_a(P)\in\F_q$.
\end{remark}

\subsection{Small degrees}

For comparison, the following counts use $q=2$ and $\phi_T=T+\tau^r$. They count squarefree composite moduli satisfying the scalar test, without the extra restriction \eqref{eq:BHS}. The last row is the Bae--Hu--Sha count $C_2(n)$.

\begin{table}[ht]
\centering
\small
\setlength{\tabcolsep}{5pt}
\renewcommand{\arraystretch}{1.35}
\begin{tabular}{c|ccccccccccc}
\toprule
$r\backslash n$ & 2 & 3 & 4 & 5 & 6 & 7 & 8 & 9 & 10 & 11 & 12 \\
\midrule
1 & 1 & 2 & 1 & 0 & 6 & 0 & 5 & 2 & 12 & 0 & 77 \\
2 & 1 & 0 & 1 & 0 & 8 & 0 & 6 & 0 & 14 & 0 & 246 \\
3 & 1 & 2 & 1 & 0 & 11 & 0 & 1 & 32 & 4 & 0 & 369 \\
4 & 1 & 0 & 1 & 0 & 4 & 0 & 6 & 0 & 12 & 0 & 246 \\
\midrule
BHS & 1 & 0 & 1 & 0 & 5 & 0 & 6 & 0 & 15 & 0 & 157 \\
\bottomrule
\end{tabular}
\caption{Small-degree counts for $q=2$ and $\phi_T=T+\tau^r$; the last row is the Bae--Hu--Sha count.}
\end{table}

To reproduce an entry, start with $H(z)=1$. For each prime $P$ of degree $d<n$, form the matrix $U_P$ of $x\mapsto Tx+x^{2^r}$ in the power basis of $k_P$, and compute the iterated power $U_P^{2^n}$ (starting with $U_P$ and squaring $n$ times). If the result equals $U_P$, multiply $H$ by $1+z^d$ modulo $z^{n+1}$. The answer is $[z^n]H(z)$ by Lemma~\ref{lem:U}. Omitting degree $n$ rules out single primes. In rank one the same table row can be obtained by testing $T^{2^n}\equiv T\pmod{P-1}$ instead.

\subsection{Universal polynomials in higher rank}\label{subsec:fixedrank}

For $r\ge2$ let $U_r(n)$ have the same meaning as $U_1(n)$ with rank one replaced by rank $r$.

\begin{proposition}\label{prop:fixedrank}
Fix $r\ge2$.
\begin{enumerate}[(1)]
\item There is an integral Drinfeld module $\phi$ of rank $r$ such that
\[
  T^2\mid\mu_\phi(P)\qquad(\deg P>1).
\]
In particular $\mu_\phi(P)$ is squarefree if and only if $\deg P=1$.
\item A monic squarefree composite $g$ passes the scalar test for every integral Drinfeld module of rank $r$ if and only if $g\mid T^q-T$. The same holds if one considers only modules with good reduction at every $P\mid g$. Thus
\[
 U_r(n)=\begin{cases}\displaystyle\binom qn& (2\le n\le q),\\
 0&\text{otherwise}.\end{cases}
\]
\end{enumerate}
\end{proposition}

\begin{proof}
Set $H=T^{q^2}-T^q=(T^q-T)^q$. Put $b=0$ for $r=2$ and $b=1$ for $r>2$. Over $K$ take
\[
 W=T+a_1\tau+a_2\tau^2+b\tau^r,\qquad a_1=-T-b-a_2,
\]
\[
 a_2=\frac{1-T^2+T^{q+1}+b(T^q-T^{q^r})}{H}.
\]
Then $W(1)=T+a_1+a_2+b=0$, and
\[
 W(T)=T^2+(-T-b-a_2)T^q+a_2T^{q^2}+bT^{q^r}=1
\]
by the definition of $a_2$. For $r=2$ the numerator $1-T^2+T^{q+1}$ of $a_2$ is nonzero.

Define $\phi_T(x)=H^{-1}W(Hx)$. Its coefficient at $\tau^i$ is multiplied by $H^{q^i-1}$, so this defines an integral module of rank $r$ (the top coefficient $bH^{q^r-1}\in A$ for $r>2$, resp. $H^{q^2-1}$ for $r=2$) and generic characteristic (the $\tau^0$-coefficient is $T$). At each nonlinear $P$ the element $H=(T^q-T)^q$ is a unit: a root $\theta$ of $H$ satisfies $\theta^q=\theta$, hence $\theta\in\F_q$. Thus
\[
                T/H\ \xrightarrow{\ \phi_T\ }\ 1/H\
                \xrightarrow{\ \phi_T\ }\ 0
\]
is a chain with nonzero middle term in the reduction: $\phi_T(1/H)=H^{-1}W(1)=0$ and $\phi_T(T/H)=H^{-1}W(T)=1/H$. Its cyclic submodule has annihilator $(T^2)$; in particular, $T^2\mid\mu_\phi(P)$. At a linear prime every $\F_q$-linear operator on $k_P$ is a scalar in $\F_q$, so the minimal polynomial divides $T^q-T$. This proves (1) and the first assertion of (2).

For the good reduction assertion suppose that $P\mid g$ has degree $d\ge2$. Write $\theta=T\bmod P$ and choose $z\in k_P\setminus\F_q$. With $b$ as above we seek a local operator $U=\theta+a_1\tau+a_2\tau^2+b\tau^r$ such that $U(1)=0$, $U(z)=1$. This amounts to
\[
 \begin{pmatrix}1&1\\ z^q&z^{q^2}\end{pmatrix}
 \begin{pmatrix}a_1\\ a_2\end{pmatrix}
 =
 \begin{pmatrix}-\theta-b\\ 1-\theta z-bz^{q^r}\end{pmatrix} .
\]
The determinant $z^{q^2}-z^q$ is nonzero. For $r>2$ the leading coefficient $b=1$ is one. For $r=2$ the leading coefficient is $a_2$, whose numerator is $1+\theta(z^q-z)$. The image of $z\mapsto z^q-z$ has $q^{d-1}$ elements, so we can avoid both $0$ and $-1/\theta$ unless $(q,d)=(2,2)$. In that case the only nonzero value is $1$ and $\theta\ne1$. Lift the coefficients by the Chinese remainder theorem, prescribing leading coefficient one at all other primes of $g$. Since $U^2(z)=0$ and $U(z)=1$, the element $z$ generates a submodule with annihilator divisible by $T^2$, so Proposition~\ref{prop:local} excludes $g$. The count follows by choosing distinct linear factors (there are $q$ of them, and any squarefree product of $2\le n\le q$ of them satisfies both conditions), and no composite of degree $>q$ can pass.
\end{proof}

\subsection{A family obtained by Artin--Schreier descent}\label{subsec:descent}

Fix $c\in\F_q^\times$ and identify $A$ with a subring of $A'=\F_q[t]$ by
\[
 T=w(t)=t^p-c^{p-1}t .
\]
For $m\ge1$, $(m,p)=1$ and $0\ne\D\in A$ put
\begin{equation}\label{eq:descent}
 \psi_t=t+\D(w(t))\tau^m,\qquad
 \phi_T=\psi_{w(t)}=\psi_t^p-c^{p-1}\psi_t .
\end{equation}
Here the power of $\psi_t$ denotes composition. For a prime $P$ of degree $s$ write
\[
 \theta=T\bmod P,\qquad j_P=\Tr_{k_P/\F_p}(\theta/c^p).
\]

\begin{lemma}\label{lem:descent}
The operator in \eqref{eq:descent} defines an integral Drinfeld module over $A$ of rank $pm$ with nonzero coefficient of $\tau^m$. For every $P$ we have an isomorphism of $A'$-modules
\begin{equation}\label{eq:basechange}
 A'\otimes_A\phi(k_P)\simeq\psi(A'/P(w(t))A').
\end{equation}
If $j_P\ne0$ and $(s,m)=1$, then
\[
 \mu_\phi(P)=P-N_{\F_{q^{ps}}/\F_q}(\D(\theta)).
\]
\end{lemma}

\begin{proof}
Translation by $c$ sends $\psi_t$ to $\psi_t+c$ and fixes $\psi_{w(t)}$, because direct expansion gives $w(t+c)=(t+c)^p-c^{p-1}(t+c)=t^p-c^{p-1}t=w(t)$. The invariant ring is $A$, as is seen by writing a polynomial in the basis $1,t,\ldots,t^{p-1}$ over $A$ and comparing the highest nonconstant term under translation. The coefficient of $\tau^0$ is $T$, $\deg_\tau\phi_T=pm$, and the coefficient of $\tau^m$ is
\[
 \D(w(t))\Bigl(\sum_{i=0}^{p-1}t^i(t^{q^m})^{p-1-i}-c^{p-1}\Bigr)
 =\D(w(t))\frac{w(t^{q^m})-w(t)}{t^{q^m}-t}\ne0,
\]
since $w(t^{q^m})-w(t)=(t^{q^m}-t)^p-c^{p-1}(t^{q^m}-t)$ and $t^{q^m}-t\ne0$ in $\F_q(t)$. Thus the rank is $pm$.

\emph{Base change.} Consider the map
\[
 A'\otimes_A\phi(k_P)\longrightarrow\psi(A'/P(w(t))A'),
 \qquad a\otimes x\longmapsto\psi_a(x).
\]
Indeed $\psi_{w(t)}$ preserves $k_P$ and acts there as $\phi_T$, so the map is well defined and $A'$-linear. Since $t^{q^m}-t\in A$, induction gives
$\psi_t^j(x)=t^jx+\sum_{i<j}t^ix_i$ with $x_i\in k_P$ for $0\le j<p$. Hence the map is triangular with identity diagonal (with respect to the $A$-basis $1,\ldots,t^{p-1}$), so it is bijective. Extending scalars in an invariant-factor decomposition replaces each invariant factor $f_i(T)$ by $f_i(w(t))$, so the annihilator on the right is generated by $\mu_\phi(P)(w(t))$.

\emph{The local annihilator.} Take $w(\alpha)=\theta$. Iterating the equation for $\alpha/c$ gives
\[
 \alpha^{q^s}=\alpha+j_Pc,\qquad
 j_P=\Tr_{k_P/\F_p}(\theta/c^p).
\]
Consequently $P(w(t))$ is irreducible if $j_P\ne0$ and splits into $p$ distinct primes of degree $s$ if $j_P=0$. When $j_P\ne0$ and $(s,m)=1$, Lemma~\ref{lem:cycle} over $A'$ gives the annihilator $P(w(t))-a$, where $a=N_{\F_{q^{ps}}/\F_q}(\D(\theta))$, including the case $P\mid\D$. As $\deg P(w(t))=ps$ and $(m,ps)=1$, the bound $\deg\mu_\phi(P)\le\deg P$ forces the annihilator of \eqref{eq:basechange} to be generated by an element of $A$ of the form $P-a'$ with $a'\in\F_q$; reducing $P(w(t))-a$ modulo the description shows $a'=a$. Thus $\mu_\phi(P)=P-a$.
\end{proof}

For example, if $q=2$ and $c=m=\D=1$, then $\phi_T=T+(T+1)\tau+\tau^2$.

\begin{theorem}\label{thm:descent}
For the family \eqref{eq:descent} the following hold.
\begin{enumerate}[(1)]
\item For fixed $\phi$ we have $F_\phi(n)\ll_{\phi,q}q^n/n^4$. For fixed nonconstant $u$ and every integer $J\ge1$,
\[
 F_\phi(n;u)\ll_{\phi,q,u,J}q^n/n^J.
\]
\item A monic squarefree $u$ divides some scalar Carmichael polynomial for $\phi$ if and only if it is admissible. For every admissible $u$ and infinitely many $n$,
\[
 J_\phi(n;u)\ge q^{\,n-O(n^{1-\delta})}
\]
with $\delta$ as in Theorem~\ref{thm:main}. The same products work simultaneously for a fixed $c$, finitely many $m$ and any finite collection of nonzero $\D$ for which $u$ is admissible.
\end{enumerate}
\end{theorem}

\begin{proof}
For (1), take $\PP_n$ and $\EE$ as in the proof of Proposition~\ref{prop:upperfamily}. Let $P\in\PP_n\setminus\EE$, $s=\deg P$, $h=(m,s)$ and $w(\alpha)=\theta$. By \eqref{eq:basechange}, $w(t)^{q^n}-w(t)$ annihilates the $\psi$-module at every prime above $P$.
If $j_P\ne0$, let $B_0$ be the minimal polynomial of $\theta$ over $\F_{q^h}$. By comparing degrees, the minimal polynomial of $\alpha$ over the same field is $B_0(w(t))$. Since $(m,ps)=h$, Lemma~\ref{lem:cycle} gives
\[
 B_0(w(t))-c_0\mid w(t)^{q^n}-w(t),\qquad
 c_0=N_{\F_{q^{ps}}/\F_{q^h}}(\D(\theta))\ne0 .
\]
Thus $B_0(X)-c_0\mid X^{q^n}-X$ by monic division and substitution.
If $j_P=0$, let $B_0$ be the minimal polynomial of $\alpha$ over $\F_{q^h}$. In this case $\alpha\in k_P$ and Lemma~\ref{lem:cycle} gives
\[
 B_0(t)-c_0\mid w(t)^{q^n}-w(t),\qquad
 c_0=N_{k_P/\F_{q^h}}(\D(\theta))\ne0 .
\]
For each root $x$ of $B_0-c_0$ we have $x^{q^n}-x\in c\F_p$ (as $w(x^{q^n})=w(x)$ implies $x^{q^n}-x$ is fixed by translation), whence $x^{q^{pn}}=x$.
In either case, set $h_P=h$ and $H_P=B_0-c_0$. Then $\deg H_P=s/h$, $H_P+c_0$ is irreducible over $\F_{q^{h_P}}$, and every irreducible factor of $H_P$ over that field has degree dividing $pn$. For each possible $c_0$ let $\beta$ be a root of $B_0=H_P+c_0$. We recover $P$ as the minimal polynomial over $\F_q$ of $\beta$ if $j_P\ne0$ and of $w(\beta)$ if $j_P=0$. Thus at most $2(q^m-1)$ primes give the same pair $(h_P,H_P)$. Apply Lemmas~\ref{lem:patterns} and \ref{lem:listbound} with $b_0=p$ and $r_0=m$. As in Proposition~\ref{prop:upperfamily}, we have $t+a\ge4$; when $u\ne1$, a fixed prime divisor of $u$ gives $S(g)>0$ for all sufficiently large $n$, so every such $g$ belongs to the exceptional set of Lemma~\ref{lem:patterns}.

For (2), necessity follows from Proposition~\ref{prop:local}. Since
\[
 j_P=\Tr_{\F_q/\F_p}\bigl(-[T^{s-1}]P/c^p\bigr),
\]
we can impose $j_P=1$ by prescribing the coefficient of $T^{s-1}$. Take $d=kl+1$, $e=d+l$, where $l$ is the least common multiple of the chosen $m$. In both degrees Lemma~\ref{lem:shifts} supplies primes with $j_P=1$ (and $j_P$ depends only on the coefficient prescribed there, not on $b_0,b_1$ other than through $[T^{s-1}]P$). By Lemma~\ref{lem:descent} the local annihilators are all of the form $P-a$ with $a\in\F_q$, and $a$ depends on $\D$ and on $\theta$ but lies in $\F_q$ in all cases; hence the set $\widetilde D(P)$ of the proof of Theorem~\ref{thm:main} works for the whole family. Apply Theorem~\ref{thm:twodegree}(2) with $D_P=\widetilde D(P)$ and $m_0=(\deg u)!$, as in the proof of Theorem~\ref{thm:main}.
\end{proof}

\begin{corollary}\label{cor:descentpairs}
Fix $c$ and finitely many $m$ as in \eqref{eq:descent}, and take $\D=1$. If $s>1$ is prime to $p$ and to each $m$, at least
\[
 \binom{(1-1/p)\mathcal T_q(s)}{2}
\]
monic squarefree composite polynomials of degree $2s$ satisfy \eqref{eq:BHS}, \eqref{eq:carlitz} and the scalar test for all these modules. If $p$ is odd and $q>685090p^2$, their number is $\asymp q^{2s}/s^4$.
\end{corollary}

\begin{proof}
Translation $T\mapsto T+a$ permutes the pairs $P,P-1$ and changes $[T^{s-1}]P$ by $sa$, as follows from $[T^{s-1}](P(T+a))=[T^{s-1}]P+sa$ (the only contribution comes from expanding $T^{s-1}$ in $P(T+a)$). Since $p\nmid s$, the values of $j_P$ are equidistributed in $\F_p$. For each $P$ with $j_P\ne0$ all the local annihilators equal $P-1$ by Lemma~\ref{lem:descent}. Take two distinct such primes. Their product has degree $2s$, so $\deg P=s\mid2s$ gives \eqref{eq:BHS}. Since $P-1$ is irreducible of degree $s$, it divides $T^{q^{2s}}-T$, giving \eqref{eq:carlitz}; the same divisibility and the local annihilators give the scalar test for all the descent modules. The last assertion follows from \cite[Theorem 1.1]{SawinShusterman} and Proposition~\ref{prop:pairs}.
\end{proof}

\subsection{Prescribed generators for the Carlitz module}\label{subsec:generators}

We may impose the generator condition of Corollary~\ref{cor:carlitz} at the new primes in the completion. Throughout this subsection $C$ denotes the Carlitz module, independently of the module $\phi$ for which we complete $u$.

\begin{theorem}[Simultaneous generators]\label{thm:short}
There is a $\gamma=\gamma(q)>0$ such that the products in parts (2) and (3) of Theorem~\ref{thm:main} may be chosen with the following properties at every $P\mid g/u$. Put $s=\deg P$ and $\theta=T\bmod P$.
\begin{enumerate}[(1)]
\item If $q>2$, every $0\ne a\in A$ with $\deg a\le\gamma s$ generates $C(k_P)$.
\item If $q=2$, $T^3$ generates $C(k_P)$. For $2\le\deg a\le\gamma s$, the element $a$ generates $C(k_P)$ if and only if
\begin{equation}\label{eq:binarytrace}
 \Tr_{k_P/\F_2}\left(\frac{a(\theta)}{\theta^2}\right)
 =\Tr_{k_P/\F_2}\left(\frac{a(\theta)}{(\theta+1)^2}\right)=1 .
\end{equation}
\end{enumerate}
\end{theorem}

\begin{proposition}[Prime powers]\label{prop:lift}
In Theorem~\ref{thm:short} one may require each of the indicated generators to generate $C(A/P^jA)$ for every $j\ge1$ at the same time. The monic generator of its annihilator in $C(A/P^jA)$ is then $(P-1)P^{j-1}$.
\end{proposition}

We next give the density for a fixed list of elements. Let $1\in S\subseteq\F_q^\times$ and $\mathbf a=(a_1,\ldots,a_t)$ with $t\ge1$ and $0\ne a_i\in A$. Write $\PP_s(S,\mathbf a)$ for the set of primes $P$ of degree $s$ such that
\[
 \begin{array}{ll}
 P-c\ \text{is squarefree} &(c\in S),\\
 a_i\ \text{generates } C(k_P)&(1\le i\le t).
 \end{array}
\]
For each prime $\lambda$ let $b_\lambda=q^{\deg\lambda}$ and let $V_\lambda$ be the $k_\lambda$-span of the classes $\bar a_i$ in $C(K)/C_\lambda(K)$. With $V_\lambda^*=\operatorname{Hom}_{k_\lambda}(V_\lambda,k_\lambda)$ put
\[
 \beta_\lambda=\frac{\#\{\ell\in V_\lambda^*:
               \ell(\bar a_i)=0\text{ for some }i\}}{\#V_\lambda^*}.
\]

\begin{theorem}\label{thm:density}
If $q>2$, then
\[
 \lim_{s\to\infty}\frac{\#\PP_s(S,\mathbf a)}{\pi_q(s)}
 =\prod_\lambda\left(1-\frac{\#S}{b_\lambda(b_\lambda-1)}
                     -\frac{\beta_\lambda}{b_\lambda}\right)>0.
\]
For $\mathbf a=(1)$ we have $\beta_\lambda=1/b_\lambda$ for every $\lambda$.
\end{theorem}

\begin{corollary}\label{cor:binary}
Over $\F_2$ we have
\[
 \lim_{s\to\infty}\frac{\#\PP_s(\{1\},(T^3))}{\pi_2(s)}
 =\frac18\prod_{\deg\lambda\ge2}
 \left(1-\frac1{b_\lambda(b_\lambda-1)}-\frac1{b_\lambda^2}\right)>0.
\]
\end{corollary}

Taking $S=\{1\}$ adds the generator conditions to the prime count in Corollary~\ref{cor:intersection}. Taking $S=\F_q^\times$ imposes the squarefreeness of all nonzero constant shifts required in Proposition~\ref{prop:rank1universal}. We prove the results of this subsection in Section~\ref{sec:generators}.

\section{Carlitz generators}\label{sec:generators}

\subsection{A division field}

Write $C[\lambda]$ for the roots of $C_\lambda$ in an algebraic closure of $K$. We first estimate the number of primes at which condition (2) of Corollary~\ref{cor:carlitz} fails for a given $\lambda$.

\begin{lemma}\label{lem:division}
Let $\lambda$ be a prime of degree $k$, $b=q^k>2$, $a\in A\setminus C_\lambda(K)$ and $J_a=\max(1,\deg a)$. The splitting field $L$ of $C_\lambda(Y)-a$ over $K$ is geometric and satisfies
\[
 [L:K]=b(b-1),\qquad g_L\ll_q (k+J_a)[L:K].
\]
For $s>k$ we have
\begin{equation}\label{eq:division}
\begin{split}
 &s\,\#\{P:\deg P=s,\ \lambda\mid P-1,\ a\bmod P\in C_\lambda(k_P)\}\\
 &\hspace{18mm}=\frac{q^s}{b(b-1)}+O_q((k+J_a)q^{s/2}).
\end{split}
\end{equation}
\end{lemma}

\begin{proof}
Write $C_\lambda(Y)=\sum_{i=0}^k c_iY^{q^i}$. By \eqref{eq:carlitzcoeff},
\[
\deg c_i=(k-i)q^i,\qquad C_\lambda(Y)\equiv Y^b\pmod\lambda .
\]
\begin{claim}
$E=K(C[\lambda])$ has group $k_\lambda^\times$, is totally ramified at $\lambda$, unramified at every other finite place, at most tamely ramified at infinity, and has genus $O_q((k+1)(b-1))$.
\end{claim}
The torsion $V=C[\lambda]$ is a one-dimensional $k_\lambda$-space by separability (derivative $\lambda\ne0$) and cardinality ($b$ points). Since $C_\lambda(Y)/Y$ is Eisenstein at $\lambda$ (its non-leading coefficients are divisible by $\lambda$ and its constant term is $\lambda$ with $v_\lambda(\lambda)=1$), the extension $E/K=K(V)/K$ is totally ramified at $\lambda$ of degree $b-1$. The action of the Galois group on $V\setminus\{0\}$ is faithful, and $k_\lambda^\times$ acts simply transitively on $V\setminus\{0\}$, so the group is $k_\lambda^\times$. The extension is unramified at all other finite primes by separable reduction and at most tamely ramified at infinity. The Hurwitz formula, using the Eisenstein equation at $\lambda$ and the tame contribution at infinity, then gives the genus bound $O_q(b)=O_q((k+1)(b-1))$.

Choose $y$ with $C_\lambda(y)=a$. The group of $L=E(y)$ over $E$ acts by translations in $V$ and is stable under multiplication by every element of $k_\lambda^\times$ (conjugation by the Galois action of $E/K$). If it were trivial, averaging $y$ over $\Gal(E/K)$ would give a preimage in $K$. Thus the group is $V$. Conjugation by a scalar other than one shows that every translation is a commutator. Any constant subextension is therefore contained in $E$, proving geometricity (as $E$ is geometric: it is totally ramified at the finite prime $\lambda$ besides at most tame ramification at $\infty$, and a constant extension would be unramified at $\lambda$, contradiction).

We bound the different of $L/E$.
\begin{claim}
$\deg\Diff_{L/E}\le O_q((k+J_a)(b-1)^2)$.
\end{claim}
For a nonzero $\F_p$-linear form $\chi$ on $V$ put
\[
 D_\chi(Y)=\prod_{v\in\ker\chi}(Y-v),\qquad
 \gamma=D_\chi(u),\quad \chi(u)=1.
\]
The polynomial $D_\chi$ is additive, as follows by adjoining one basis vector at a time to its space of zeros. Grouping the roots by cosets gives
$C_\lambda=D_\chi^p-\gamma^{p-1}D_\chi$. Thus $D_\chi(y)/\gamma$ generates the degree-$p$ subfield corresponding to $\ker\chi$ and satisfies
\[
                         Z^p-Z=a/\gamma^p .
\]
Normalize valuations first on $K$. Nonzero elements of $V$ are units away from $\lambda$ at finite places and have valuation $1/(b-1)$ at $\lambda$. The product defining $\gamma$ has $b/p$ such factors. At infinity the Newton polygon of $C_\lambda(Y)/Y$ has vertices $(q^i-1,-(k-i)q^i)$. Reading its slopes gives the valuations
\[
 -1/(q-1)+h\quad\text{with multiplicity }(q-1)q^{k-1-h},
 \qquad 0\le h<k.
\]
For $1\le h<k$ the subspace of valuation at least $-1/(q-1)+h$ has $q^{k-h}$ elements including zero. It meets the coset $\chi=1$ in at most $q^{k-h}/p$ elements. Hence
\[
 v_\infty(\gamma)\le-\frac b{p(q-1)}
       +\sum_{h=1}^{k-1}\frac{q^{k-h}}p<0 .
\]
More precisely, the preceding sum is
\[
 -\frac b{p(q-1)}+\frac1p\sum_{h=1}^{k-1}q^{k-h}
 =-\frac q{p(q-1)},
\]
so $-pv_\infty(\gamma)\ge q/(q-1)>0$. Thus $\gamma^{-p}$ adds no poles at infinity, and the poles of $a$ at infinity have total degree at most $J_a(b-1)$. At $\lambda$, the valuation of $\gamma$ in the normalization of $K$ is $b/[p(b-1)]$; after passing to the normalized valuation of $E$, the pole order of $\gamma^{-p}$ is at most $b$. Since the place above $\lambda$ has degree $k$, its contribution to the pole divisor has degree at most $bk$. All other finite contributions are units. Consequently the pole divisor of $a/\gamma^p$ on $E$ has degree at most $bk+J_a(b-1)$. At a pole of order $m$ in the normalized valuation of $E$, multiplying $Z$ by a uniformizer to the power $\lceil m/p\rceil$ gives an integral equation with discriminant exponent $p(p-1)\lceil m/p\rceil$. Elsewhere the equation is unramified. Each degree-$p$ subfield thus has different of degree $O_q((k+J_a)(b-1))$ over $E$.

The degree of the different of $L/E$ is the sum of these degrees over the $(b-1)/(p-1)$ hyperplanes. Indeed, for a hyperplane $H$, the tower formula gives $\deg\Diff_{L^H/E}=\bigl(\deg\Diff_{L/E}-\deg\Diff_{L/L^H}\bigr)/|H|$, and in Hilbert's different formula each nonidentity inertia element is omitted by exactly $b/p=|H|$ hyperplanes, which yields the asserted additivity. Applying the Hurwitz formula gives the stated genus bound (see \cite[Ch.~III]{Stichtenoth}).

At $P\ne\lambda$ Frobenius acts on $V$ as $P\bmod\lambda$, by \eqref{eq:carlitzcoeff}. The extension $L/K$ is unramified there, since $C_\lambda(Y)-a$ is monic with derivative $\lambda$. Once $\lambda\mid P-1$, one root modulo $P$ gives all the roots (the roots differ by elements of $V$). Thus the conditions in \eqref{eq:division} count exactly the degree-$s$ primes that split completely in $L$. Above each unramified $\F_{q^s}$-rational point of the base, there are either zero or $b(b-1)$ rational points, since the cover is Galois. Discarding infinity, the primes above $\lambda$ and base points in proper subfields costs $O_q(k+q^{s/2})$ after division by $b(b-1)$. Each remaining split prime gives $s$ base points. The Hasse--Weil bound \cite[Theorem 5.2.3]{Stichtenoth} now gives the formula.
\end{proof}

\subsection{Simultaneous generators}

\begin{proof}[Proof of Theorem~\ref{thm:short}]
In Lemma~\ref{lem:shifts} take $b_0\in\F_q^\times\setminus\{1\}$ if $q>2$, and $b_0=b_1=1$ if $q=2$. In the first case $P-1$ has no linear factor. In the second, $T$ and $T+1$ both divide $P-1$. For $c=0,1$,
\[
 C_{T+c}((\theta+c)y)=(\theta+c)^2(y^2+y).
\]
Thus the two linear factors give precisely \eqref{eq:binarytrace}. For $a=T^3$, the first trace is $\Tr_{k_P/\F_2}(\theta)$. For the second, use
\[
 \frac{\theta^3}{(\theta+1)^2}
   =\theta+\frac1{\theta+1}+\frac1{(\theta+1)^2}
\]
and observe that the last two terms have equal traces because they are interchanged by Frobenius. Hence both traces reduce to $\Tr_{k_P/\F_2}(\theta)$, which equals $[T^{s-1}]P=b_1=1$.

Put $z=\lfloor\eta s\rfloor$ with the parameter $\eta$ of Lemma~\ref{lem:shifts}. The lemma gives at least $c_*q^s/s^q$ primes with a fixed $c_*>0$. Put
\[
 R=\lfloor\gamma s\rfloor,\quad W=2R,\qquad
 0<\gamma<\min(\eta/2,1/50).
\]
For nonlinear $\lambda\mid P-1$ put $k=\deg\lambda$. Thus $k>z$. We count failures of the generator test for all $O_q(q^R)$ elements in the indicated degree ranges, omitting the trace restriction in this count.
A rational preimage of $a$ under $C_\lambda$ belongs to $A$ by monicity: if $C_\lambda(x)=a\in A$ then $x\in A$, since $C_\lambda$ is monic in $x$ and $A$ is integrally closed. Iteration of $C_T$ gives
\begin{equation}\label{eq:height}
 \deg C_\lambda(x)=
 \begin{cases}
 q^k\deg x &(\deg x\ge1,\ x\notin\F_q),\\
 q^{k-1} &(x\in\F_q^\times),
 \end{cases}
\end{equation}
for $q>2$; and for $q=2$ the polynomials of degree at most one form a stable subspace, while $\deg C_\lambda(x)=2^k\deg x$ for $\deg x\ge2$. Indeed $\deg C_\lambda(x)=q^k\deg x$ when $\deg x\ge1$ and $x\notin\F_q$ because $\deg c_i+dq^i<(d)q^k$ for $i<k$ (as computed from $\deg c_i=(k-i)q^i$: the largest of $(k-i+d)q^i$ is attained at $i=k$ for $d\ge2$, and at $i=k-1$ one compares $(d+1)q^{k-1}<dq^k$ for $d\ge2$); for $x\in\F_q^\times$ one has $x^{q^i}=x$ and $\sum_ic_i$ has degree $q^{k-1}$ with unique leading term $c_{k-1}$ when $q>2$, because $(k-i)q^i$ is strictly increasing for $i\le k-1$. Thus $a\notin C_\lambda(K)$ in the ranges under consideration for large $s$. The same degree calculation shows that each $a$ is nontorsion.

\emph{The range $z<k<s/2-W$.} Writing $N$ for the number of excluded primes in this range and summing \eqref{eq:division} over $\lambda$ and $a$ using $\pi_q(k)\le q^k/k$, we obtain
\[
 sN\ll_q q^R\sum_{z<k<s/2-W}
 \frac{q^k}{k}\left(q^{s-2k}+(k+R)q^{s/2}\right)
 \ll_q q^R(q^{s-z}+s^2q^{s-W}).
\]

\emph{The range $k>s/2+W$.} By Corollary~\ref{cor:carlitz} a failure implies $P\mid C_H(a)$, where $H=(P-1)/\lambda$ has degree $i<s/2-W$. For each such $H$ the polynomial $C_H(a)$ is nonzero of degree at most $(R+1)q^i$. The sum of these degrees over $a,H$ is
\[
 \ll_q (R+1)q^R\sum_{i<s/2-W}q^{2i}\ll_q(R+1)q^{R+s-2W}.
\]
Both ranges together exclude $o(q^s/s^q)$ primes.

\emph{The range $|k-s/2|\le W$.} We remove the primes with such a factor once for all $a$. Write $P=1+\lambda H$. For any nonlinear prime $D$ of degree at most $z$, $P\bmod D$ avoids all $q$ constants, by primality and Lemma~\ref{lem:shifts}. This excludes $q$ classes of $H$ modulo $D$. Lemma~\ref{lem:blocksieve} applies with $B=q$, $\xi=1/2$, $\rho_D=q^{1-\deg D}$ and $E=0$, since $(4K_0+6)z\le s/8<s-k$. The prime polynomial theorem gives $V(z)\asymp_q z^{-q}$. Hence the number removed is
\[
 \ll_{q,\eta}\sum_{|k-s/2|\le W}
       \frac{q^k}{k}\frac{q^{s-k}}{s^q}
 \ll_{q,\eta}(\gamma+1/s)\frac{q^s}{s^q}.
\]
Choose $\gamma$ small enough that at least $(c_*/2)q^s/s^q$ primes remain for large $s$. Use these primes in both degrees in the proof of Theorem~\ref{thm:main}(3).
\end{proof}

\subsection{The joint density}

\begin{proof}[Proof of Theorem~\ref{thm:density}]
\emph{The division fields.}
Fix a finite set of primes $\lambda$, writing $b=b_\lambda$. For each, the $\lambda^2$-torsion field has group $(A/\lambda^2A)^\times$ of size $b(b-1)$ and Frobenius $P\bmod\lambda^2$ away from $\lambda$. Indeed, the torsion is cyclic since there are $b^2$ distinct points, only $b$ of which are killed by $\lambda$, and $C_{\lambda^2}(Y)/C_\lambda(Y)$ is Eisenstein at $\lambda$ by $C_\lambda(Y)\equiv Y^b\bmod\lambda$ and its constant coefficient $\lambda$. The action on a generator is faithful, and Frobenius follows from $C_P(Y)\equiv Y^{q^{\deg P}}\bmod P$. Each field is totally ramified at its own prime and unramified at every other finite place by separable reduction. Thus inertia at each of these primes projects onto its own factor and trivially onto the others. Their compositum $E$ therefore has product group and is geometric, since the inertia groups generate it.

Over the $\lambda$-torsion field choose preimages under $C_\lambda$ of representatives of a basis of $V_\lambda$. As in Lemma~\ref{lem:division}, the translation group is the full dual of $V_\lambda$ with values in $C[\lambda]\simeq k_\lambda$. Indeed it is an additive subgroup invariant under all nonzero scalars. A proper subspace would give a nonzero linear combination with a preimage in the torsion field, by applying the corresponding Carlitz operators to the chosen preimages. Averaging this preimage over the Galois group of order $b-1$ gives a preimage over $K$, a contradiction. A scalar other than one acts by conjugation on this translation group, so the group is contained in the derived group of the extension over $K$. Its maximal abelian subextension is exactly the $\lambda$-torsion field. Consequently adjoining $E$ leaves the full translation group for each $\lambda$.
Let $L$ be the compositum of $E$ with the chosen division fields. Then $\Gal(L/E)$ projects onto each translation group and is stable under independent nonzero scalars in each factor. Subtracting the identity from the action of a scalar different from one in just one coordinate isolates that coordinate, so $\Gal(L/E)$ is the direct product. The same commutator argument shows that $L$ is geometric, since any constant subextension would lie in $E$.

\emph{The local factors.} By the Chebotarev theorem \cite{MurtyScherk}, the limiting proportion of primes whose Frobenius lies in any union $B$ of conjugacy classes in the Galois group is $\#B$ divided by the order of the group. The congruences $P\equiv c\bmod\lambda^2$ with $c\in S$ exclude $\#S$ of the $b(b-1)$ unit classes. Failure of a generator test at $\lambda$ requires $P\equiv1\bmod\lambda$ and $a_i\in C_\lambda(k_P)$ for some $i$ by Corollary~\ref{cor:carlitz}. Among the $b$ lifts of $1$ modulo $\lambda^2$, the class $P\equiv 1\pmod{\lambda^2}$ is already excluded by the squarefreeness of $P-1$. For an element of $\Gal(L/K)$ lying over one of the remaining $b-1$ lifts, its action on the chosen preimages gives a translation $\ell\in V_\lambda^*$, and $a_i\bmod P$ has a $k_P$-rational preimage precisely when $\ell(\bar a_i)=0$. Because conjugation scales $\ell$ by a nonzero scalar, the condition that $\ell(\bar a_i)=0$ for some $i$ is conjugation-invariant, so we may count group elements in the fibre over each lift, where $\ell$ is uniformly distributed on $V_\lambda^*$. Since the extensions by these preimages have separable reduction away from the fixed primes and the poles of the representatives, the Frobenius test applies there. A change of representatives changes no test away from finitely many primes. The proportion allowed at $\lambda$ is therefore
\[
 1-\frac{\#S}{b(b-1)}-\frac{b-1}{b(b-1)}\beta_\lambda
 =1-\frac{\#S}{b(b-1)}-\frac{\beta_\lambda}{b}.
\]
This proves the formula for a finite set of primes.
By \eqref{eq:height}, for $k=\deg\lambda$ large enough all the classes $\bar a_i$ are nonzero. Hence $\beta_\lambda\le t/b$ for these $\lambda$. The class of $1$ is nonzero for every $\lambda$, which gives $\beta_\lambda=1/b$ for the list $(1)$. Each local factor is positive since $\#S\le q-1$, $\beta_\lambda\le1$ and $b\ge q>2$. Moreover, for all sufficiently large $k$ the local loss is
\[
 \frac{\#S}{b(b-1)}+\frac{\beta_\lambda}{b}=O_{q,t}(b^{-2}).
\]
Since $\sum_k\pi_q(k)q^{-2k}<\infty$, the sum of these losses over all $\lambda$ converges. Thus the product converges to a positive number.

\emph{The large primes.} We estimate the proportion excluded by primes $\lambda$ of degree $k>B$. For $B<k\le s/5$ sum \eqref{eq:hayes} over $b_1\in\F_q$ with modulus $F=\lambda^2$. The proportion for which $\lambda^2\mid P-c$ for some such $\lambda$ and $c\in S$ is
\[
 \ll_q \sum_{k>B}\frac{q^{-k}}k+s^2q^{-3s/10}.
\]
For $s/5<k\le s/2$ counting all monic polynomials in the indicated classes gives $O_q(sq^{-s/5})$.

For the generator condition fix $a_i$ and take $B$ large enough that $\bar a_i\ne0$ for $k>B$. Put $W=3\log_q s$. In $B<k<s/2-W$, summation of \eqref{eq:division} gives a proportion
\[
 \ll_{q,a_i}\sum_{k>B}\frac{q^{-k}}k+
       q^{-s/2}\sum_{k<s/2-W}\pi_q(k)(k+1)
 \ll_{q,a_i}\sum_{k>B}\frac{q^{-k}}k+s^{-3}.
\]
For $|k-s/2|\le W$ write $P=1+\lambda H$. Sieve $H$ against the single class $-\lambda^{-1}$ modulo each prime of degree at most a sufficiently small fixed multiple of $s$. Lemma~\ref{lem:blocksieve} with exact Chinese remainder counts gives $O_q(q^{s-k}/s)$ choices per $\lambda$, hence a proportion $O_q(\log s/s)$. Finally for $k>s/2+W$ failure implies $P\mid C_H(a_i)$ with $H=(P-1)/\lambda$. The sum of the degrees of these nonzero polynomials over all monic $H$ with $\deg H<s/2-W$ is
\[
 \ll_{a_i}\sum_{j<s/2-W}q^{2j}\ll_{a_i}q^s/s^6.
\]
Letting $s$ and then $B$ tend to infinity proves the assertion.
\end{proof}

\begin{proof}[Proof of Corollary~\ref{cor:binary}]
For $s>1$, squarefreeness at $T,T+1$ imposes one out of four unit classes modulo $(T^2+T)^2$. For $a=T^3$ both tests in \eqref{eq:binarytrace} reduce to $\Tr_{k_P/\F_2}(\theta)=1$, where $\theta=T\bmod P$. This is the nonidentity Frobenius condition in $Y^2+Y=T$, a quadratic extension ramified at infinity only. It is disjoint from the finite cyclotomic compositum, in which finite inertia generates the group. Their composite is geometric since the finite inertia groups generate the cyclotomic factor, so any constant subextension would lie in the quadratic extension, which is geometric. This gives the factor $1/8$.
The translation argument in the proof of Theorem~\ref{thm:density} applies with this enlarged abelian field and nonlinear $\lambda$. The element $T^3$ has no rational $\lambda$-preimage since a polynomial input has image of degree at most one or at least $2^{\deg\lambda+1}$. Thus $\beta_\lambda=1/b_\lambda$, and both tail arguments apply unchanged for this element.
\end{proof}

\subsection{Lifting to prime powers}

Let $a\in A$ be nontorsion for $C$, with $\deg a\le s$. Put
\[
 x_i=T^{q^i},\qquad W_0=0,\qquad W_{i+1}=(T-x_i)W_i+a(x_i).
\]
The map $\Psi(v,w)=(v^q,(T-v)w+a(v))$ satisfies
\[
 \Psi^j(v,w)=(v^{q^j},A_j(v)w+B_j(v)),\qquad
 A_j(v)=\prod_{i=0}^{j-1}(T-v^{q^i}).
\]
In particular $\Psi^j(T,0)=(x_j,W_j)$. Write
\[
 M=\lfloor s/3\rfloor,\quad r=s-M,\quad U=q^M,\quad V=q^r,
 \quad H=4s^2,\quad D=\lceil4\sqrt U\rceil .
\]

\begin{lemma}\label{lem:nonvanishing}
Let $0\ne F\in\F_q[T,v,w]$ with $\deg_T F\le HD$ and $\deg_w F\le D$. For all sufficiently large $s$ depending only on $q$ we have
\[
 F(T,x_r,W_r)\ne0.
\]
\end{lemma}

\begin{proof}
We first record a fact.
\begin{claim}
No $Z\in\overline K(v)$ satisfies $Z(v^q)=(T-v)Z(v)+a(v)$.
\end{claim}
A finite pole of maximal order would give a pole of $q$ times this order on the left. A polynomial solution would give one over $K$ by linear algebra on its coefficients. Clearing denominators would give
$h(T)a(v)=(\mathcal L-T)G(T,v)$ with $0\ne h\in A$, $G\in\F_q[T,v]$ and $\mathcal L g=g(v^q)+vg(v)$ on $\F_q[v]$, extended coefficientwise in $T$. Applying $\sum T^ig_i\mapsto\sum\mathcal L^ig_i$ gives $C_h(a)=0$ after identifying $v$ with $T$, a contradiction.

Suppose that $F(T,x_r,W_r)=0$. Choose an irreducible factor of $F$ that vanishes at $(T,x_r,W_r)$ and denote it again by $F$. If all its $w$-exponents are divisible by $q$, write it as
$\sum_{u=0}^{q-1}T^u F_u(T^q,v,w^q)$. At $(T,x_r,W_r)$ the summands vanish separately by their exponents modulo $q$. Take a nonzero summand, extract the $q$-th root after evaluation, and substitute the recurrence for $W_r$. This yields a nonzero relation at index $r-1$ since the affine substitution is injective. Take an irreducible factor and repeat.
After $j$ steps the relation at $b=r-j$ has $w$-degree at most $D'=D/q^j$ and $T$-degree at most $(H+j)D'$. The latter bound follows since each substitution adds at most the new $w$-degree to the $T$-degree. A relation independent of $w$ is impossible when its $T$-degree is less than $q^b$, by disjointness of the degree intervals after $v=T^{q^b}$. This holds throughout since $q^r>(H+s)D$ for large $s$. Thus the process stops with $D'\ge1$ and an irreducible $F_*$ whose positive $w$-exponents have largest common $p$-power divisor $\mu<q$. Moreover
\[
                  \frac{q^b}{(D')^3}\ge\frac{q^r}{D^3}
                           \gg_q q^{s/6}.
\]

Choose $i$ least with $q^i>s^{10}(D')^2$, put $t=b-i$ and $E=\lceil s^6D'\rceil$. In particular $t\ge3$ for large $s$. There is an irreducible relation $S(T,x_i,W_i)=0$ of degrees at most $(E,E,E)$. Indeed $\deg W_i\le(s+1)q^i$, and the $(E+1)^3$ monomials after substitution have degree at most $E+(s+2)Eq^i$. Since $q^i\le q s^{10}(D')^2$, their number exceeds this bound plus one for large $s$. Take an irreducible factor of a resulting relation. It involves $w$ since $E<q^i$.
The resultant in $w$ of $S(T,v,w)$ and $F_*(T,\Psi^t(v,w))$ vanishes at $v=x_i$ and has $T$-degree at most
\[
 E D'+ E(H+j+t)D'<q^i .
\]
It therefore vanishes identically by the same disjointness argument. Make $F_*,S$ monic in $w$ over $K(v)$, obtaining $U_0,V_0$. The extension $K(v)/K(v^{q^t})$ is purely inseparable. An irreducible polynomial over the smaller field is a power of one irreducible polynomial over the larger field, with multiplicity a power of $p$ (its distinct roots remain conjugate). Since the affine change of $w$ is invertible over $K(v)$, the common factor gives
\[
 U_0(v^{q^t},A_t w+B_t)=A_t^{\deg_w U_0}V_0(v,w)^\delta
\]
for a power $\delta$ of $p$. Write
$U_0=\sum_{l=0}^{m_0} u_{l}w^{\mu l}$ and $V_0=\sum_{l=0}^{m_0} z_{l}w^{\nu l}$, with $u_{m_0}=z_{m_0}=1$ and $\nu\delta=\mu$. The last equality follows since an invertible affine change preserves the largest common $p$-power of the exponents. Each $z_{l}$ has numerator and denominator degrees at most $E$ in $v$.

If $p\mid m_0$, choose the largest index $l$ prime to $p$ with $u_l\ne0$. Comparison at $w^{\mu l}$ gives
\[
 u_l(v^{q^t})=A_t^{\mu(m_0-l)}z_l(v)^\delta,
\]
since the larger indices are divisible by $p$. At $v=T^{1/q^{t-1}}$ the order of $A_t$ is $q^{t-1}$. Put $N=\mu(m_0-l)$ and let $r$ be the order of $z_l$ at this place. Comparing orders gives $q^{t-1}N+\delta r=q^tn$ for some integer $n$, where $q\nmid N$ and $|r|\le E$. If $\delta E<q^{t-1}$, reduction modulo $q^{t-1}$ forces $\delta r=0$; but then $q^t\mid q^{t-1}N$, contradicting $q\nmid N$. Therefore $\delta E\ge q^{t-1}$.

If $p\nmid m_0$, comparison at index $m_0-1$ gives
\[
 R_1(v^{q^t})=A_t^\mu S_1(v)^\delta+B_t^\mu,\qquad
 R_1=-u_{m_0-1}/m_0,\quad S_1=-z_{m_0-1}/m_0 .
\]
Over $\overline K$ define $Z_{t-1}=(R_1(v^q)^{1/\mu}-a(v))/(T-v)$, and recursively
$Z_j=(Z_{j+1}(v^q)-a(v))/(T-v)$ down to $j=0$. These are rational functions since $\mu\mid q$. Substitution gives $Z_0^\mu=S_1^\delta$. Hence $\deg_v Z_0\le E$ and $\deg_v Z_1\le(E+s+1)/q$, with degree the maximum of numerator and denominator degrees. The absence of a rational solution above gives $Z_1\ne Z_0$. Subtracting successive recurrences yields
\[
 (Z_{t-1}-Z_{t-2})(v^{q^{t-2}})
                   = A_{t-2}(v)(Z_1-Z_0)(v).
\]
Both sides of the preceding identity are nonzero because $Z_1\ne Z_0$. At $v=T^{1/q^{t-3}}$, write the order of the left side as $q^{t-2}n$ with $n\in\Z$ (the function may be a unit at this place), and write the order of $Z_1-Z_0$ as $r$. Since $A_{t-2}$ has order $q^{t-3}$, comparison gives $r=q^{t-3}(qn-1)$. As $qn-1\ne0$ for every $n\in\Z$, we obtain $|r|\ge q^{t-3}$. It follows that $q^{t-3}\le\deg_v(Z_1-Z_0)\le3E$.
In both cases $q^t\ll_q E$. Hence $q^b=q^iq^t\ll_q s^{16}(D')^3$, contradicting the earlier exponential lower bound.
\end{proof}

\begin{lemma}\label{lem:wieferich}
Uniformly for nontorsion $a\in A$ with $\deg a\le s$ we have
\[
 s\,\#\{P:\deg P=s,\ P^2\mid C_{P-1}(a)\}
                  \ll_q s^3 q^{5s/6}.
\]
\end{lemma}

\begin{proof}
Write $C_P(Y)=\sum_{i=0}^s c_iY^{q^i}$. For $i<s$, \eqref{eq:carlitzcoeff} gives
\[
 c_i/P\equiv\prod_{j=1}^i(T-T^{q^j})^{-1}\pmod P.
\]
At a root $\alpha$ of $P$ the product of the denominators up to $s-1$ is $P'(\alpha)$. Also
$((a^{q^s}-a)/P)(\alpha)=-a'(\alpha)/P'(\alpha)$ by differentiation. Expanding the recurrence gives
\[
 P'(\alpha)\big(C_{P-1}(a)/P\big)(\alpha)
                         =W_s(\alpha)-a'(\alpha).
\]
Consequently $P^2\mid C_{P-1}(a)$ implies, at every root $\alpha$ of $P$, the congruence $W_s(\alpha)=a'(\alpha)$.

For such a root put $z=\alpha^V$. Then $\alpha=z^U$ and
\[
 W_r(\alpha)=R(z),\qquad
 R(z)=\left.\frac{a'(T)-B_M(z)}{A_M(z)}\right|_{T=z^U}.
\]
The denominator is nonzero at these points since $\alpha$ has degree $s$. The numerator and denominator have degrees at most $HU$ by the recurrence. There is a nonzero $F\in\F_q[T,v,w]$ of degrees at most $(HD,D,D)$ with $F(z^U,z,R(z))=0$ identically. Indeed, after clearing denominators the degree is at most $2HDU+D$, while there are $(HD+1)(D+1)^2$ coefficients.
By Lemma~\ref{lem:nonvanishing} the polynomial $F(T,x_r,W_r)$ is nonzero for all sufficiently large $s$. It vanishes at every such $\alpha$ and has degree at most
\[
 HD+DV+D(s+1)V\ll_q s^3 q^{5s/6},
\]
since $\deg W_j\le(s+1)q^j$. Each prime counted contributes $s$ distinct roots.
\end{proof}

\begin{proof}[Proof of Proposition~\ref{prop:lift}]
Let $P$ have degree $s\ge2$. If $a$ generates $C(k_P)$ and $P^2\nmid C_{P-1}(a)$, then $a$ generates at every level. Indeed $C_P(Y)\equiv Y^{q^s}\bmod P$ and the linear coefficient is $P$. Thus for $0<\ord_P y<\infty$ we have
\[
 \ord_P C_P(y)=1+\ord_P y,\qquad
 \ord_P C_b(y)=\ord_P y\quad(P\nmid b).
\]
Here $q^s>2$ ensures that the linear term alone has least valuation in the first equality. The monic generator of the annihilator of $a$ in $C(A/P^jA)$ is therefore $(P-1)P^{j-1}$, of degree $js$.

All the elements considered in the proof of Theorem~\ref{thm:short} are nontorsion. By Lemma~\ref{lem:wieferich} the total number of primes lost on imposing $P^2\nmid C_{P-1}(a)$ for these elements is
\[
 \ll_q q^{\gamma s}s^2q^{5s/6}=o(q^s/s^q),
\]
since $\gamma<1/50$. The remaining primes suffice for the same construction.
\end{proof}

\section{Extension of the residue fields}\label{sec:extensions}

There are two different extension operations. If $M\simeq\bigoplus_P(A/PA)^{b_P}$ satisfies \eqref{eq:SC} and $B$ is the integral closure of $A$ in a finite Galois extension $L/K$ of degree $D$ unramified on the support, then $B\otimes_AM$ satisfies \eqref{eq:SC} over $B$. Indeed, $B$ is free of rank $D$ over $A$, so the new cardinality is $q^{Dn}$ for $n=\dim_{\F_q}M$. The new residue degrees over $\F_q$ are $f(P'/P)\deg P$, which divide $Dn$ since $f(P'/P)\mid D$ and $\deg P\mid n$. Unramifiedness makes each $B/PB$ reduced. This is the module analogue of \cite[Theorem 5.1]{BHS}.

In contrast, evaluating the same Carlitz action on the larger ring $B/gB$ gives an $A$-module, not this extension of scalars. The corresponding local minimal polynomials are described by the following lemma.

\begin{lemma}\label{lem:extensioncarlitz}
Let $k/k_P$ be a finite extension of degree $f$. As an $A$-module with the Carlitz action induced by $A\to k_P\to k$,
\[
C(k)\simeq A/(P^f-1)A.
\]
\end{lemma}

\begin{proof}
Write $d=\deg P$. Over $\F_q$, the $df$ embeddings of $k$ give one cycle of length $df$ for the $q$-power operator. The diagonal entries for multiplication by $T$ are the $d$ roots of $P$, each repeated $f$ times, and all cycle weights are $1$. The determinant and cyclic-vector argument of Lemma~\ref{lem:cycle} gives both minimal and characteristic polynomials equal to $P(X)^f-1$. Equality of these polynomials implies cyclicity over $A$.
\end{proof}

\begin{proposition}\label{prop:extension}
Let $L/K$ be finite separable of degree $D$, let $B$ be the integral closure of $A$ in $L$, and assume each $P$ dividing the squarefree composite $g$ of degree $n$ is unramified. Then $C(B/gB)$ satisfies the scalar identity over $A$ precisely when
\[
P^{f(P'/P)}-1\mid T^{q^{Dn}}-T\qquad(P\mid g,\ P'\mid PB).
\]
In particular, any residue degree divisible by $p$ above $g$ prevents the identity.
\end{proposition}

\begin{proof}
By the Chinese remainder theorem the module is the direct sum of the $C(B/P')$, and its dimension over $\F_q$ is $Dn$. Apply Lemmas~\ref{lem:U} and \ref{lem:extensioncarlitz}. If $p\mid f$, then $P^f-1=(P^{f/p}-1)^p$ has repeated factors.
\end{proof}

\begin{example}[Loss of stability]\label{ex:stability}
Take $g=T(T-1)$ over any $\F_q$. It satisfies \eqref{eq:carlitz} since both shifts are linear. For $L=\F_{q^p}(T)$ the extension is Galois and unramified at every finite prime, yet each prime of $g$ has residue degree $p$. Proposition~\ref{prop:extension} shows that the identity fails. In fact for any fixed nonconstant squarefree $g$, all constant extensions of degrees $p^j$ with $j>\max_{P\mid g}v_p(\deg P)$ fail the test: the residue degree is $p^j/\gcd(p^j,\deg P)$, by the compositum formula for finite fields.

Even a constant extension of degree prime to $p$ can destroy the identity. Over $\F_2$ take the same $g=T(T-1)$ and extend constants to $\F_{2^5}$. At $P=T$ the local annihilator $T^5-1$ has the irreducible factor $T^4+T^3+T^2+T+1$, since the order of $2$ modulo $5$ is $4$. Its degree does not divide $Dn=10$.
\end{example}

\subsection{Two classes of reduction primes}

In Proposition~\ref{prop:extension} put $N=Dn$ and write $f$ for an individual residue degree. We use the same $N$ for all $P\mid g$ and all primes above $P$. Let $\mu_f$ be the group of $f$-th roots of unity. We have
\begin{equation}\label{eq:roots}
 P^f-1\mid T^{q^N}-T
 \quad\Longleftrightarrow\quad
 \begin{cases}
 f\mid q^N-1,\\
 P-\zeta\mid T^{q^N}-T\quad(\zeta\in\mu_f)
 \end{cases}
\end{equation}
where the divisibilities on the right are over $\F_{q^N}$. Indeed $p\nmid f$ is necessary, and every $\zeta\in\mu_f$ is the image under $P$ of a root of $P^f-1$. Conversely the $P-\zeta$ are pairwise coprime.

\begin{proposition}\label{prop:residuedegrees}
With the above notation, the following hold.
\begin{enumerate}[(1)]
\item For $\deg P=1$ the local condition is $f\mid q^N-1$. In particular, if $g\mid T^q-T$, a constant extension of degree $D$ preserves the identity if and only if $D\mid q^{Dn}-1$.
\item Let $P=T^p-c^{p-1}T-b$ be irreducible, where $c\in\F_q^\times$ and $b\in\F_q$. For $f=1$ the local condition is
\[
 \Tr_{\F_{q^N}/\F_p}\bigl((b+1)/c^p\bigr)=0.
\]
For $f>1$ prime to $p$ it is equivalent to
\[
 f\mid q^N-1,\qquad p\mid N,\qquad
 \Tr_{\F_{q^N}/\F_{p^a}}(c^{-p})=0,\quad a=\ord_f(p).
\]
In particular, for $q=p$ and $f>1$ it is equivalent to $p\nmid f$ and $p\,\ord_f(p)\mid N$.
\end{enumerate}
\end{proposition}

\begin{proof}
For linear $P$ the second condition on the right of \eqref{eq:roots} follows from the first, since $P-\zeta$ is linear whenever $\zeta\in\F_{q^N}$; in a constant extension a linear prime has residue degree $D$.

For (2) substitute $T=cy$ in $P(T)=\zeta$. The equation becomes
\[
 y^p-y=(b+\zeta)/c^p.
\]
Its roots lie in $\F_{q^N}$ precisely when the right hand side has absolute trace zero (and the equation is separable and $\F_q$-linear up to constant, its solutions forming a coset of $\F_p$). This proves the assertion for $f=1$. For $f>1$ assume $f\mid q^N-1$. Summing the trace conditions over $\mu_f$ and using $\sum_{\zeta\in\mu_f}\zeta=0$ gives
\[
 0=\Tr_{\F_{q^N}/\F_p}(b/c^p)
   =N\Tr_{\F_q/\F_p}(b/c^p).
\]
The last trace is nonzero by irreducibility, so $p\mid N$. Under this condition it remains to have $\Tr_{\F_{q^N}/\F_p}(\zeta/c^p)=0$ for all $\zeta\in\mu_f$. Their $\F_p$-linear span is $\F_{p^a}$, since it is the ring generated by a primitive $f$-th root; so the condition is $\Tr_{\F_{q^N}/\F_p}(\zeta)=0$ for all $\zeta\in\F_{p^a}$, which by trace transitivity and the nondegenerate trace pairing is equivalent to $\Tr_{\F_{q^N}/\F_{p^a}}(c^{-p})=0$ (as $\zeta$ ranges over $\F_{p^a}$). When $q=p$ the relative trace equals $(N/a)\,c^{-p}$, giving the last assertion.
\end{proof}

For a product of distinct linear primes the condition on $D$ may also be written
\[
 p\nmid D,\qquad
 \ord_\ell(q)\mid n\!\!\prod_{\substack{\ell'\mid D,\ \ell'<\ell\\ \ell'\ {\rm prime}}}
 \!\!(\ell')^{v_{\ell'}(D)}
 \qquad(\ell\mid D,\ \ell\ {\rm prime}).
\]
Indeed $\ord_\ell(q)\mid\ell-1$, and $\ord_{\ell^j}(q)\mid\ell^{j-1}\ord_\ell(q)$ by reduction modulo $\ell$. For $g=T(T-1)$ over $\F_2$ this allows every $D=3^j$ and excludes $D=5$.

\section{Higher-dimensional actions and questions}\label{sec:rank1}

Let $E$ be an Anderson $t$-module \cite{Anderson} of dimension $b$ with an integral model on $\mathbb G_a^b$ over $A$, with $t$ identified with $T$. For our purpose, it suffices to assume that the $A$-action is given by matrices of additive polynomials, restricts to scalar multiplication on $\F_q$, and commutes with reduction. Let $\mu_E(P)$ be the minimal polynomial of $E_T$ acting on $E(k_P)$.

\begin{proposition}\label{prop:tmodule}
Let $g$ be squarefree of degree $n$. The scalar identity on $E(A/gA)$ is equivalent to
\[
\mu_E(P)\mid T^{q^{bn}}-T\qquad(P\mid g).
\]
\end{proposition}

\begin{proof}
The underlying vector space has dimension $bn$ over $\F_q$. The Chinese remainder decomposition is equivariant for each matrix of additive polynomials. Apply Lemma~\ref{lem:U}.
\end{proof}

Dimension, not Drinfeld rank, accounts for the extra factor in the exponent. For instance the direct product of $b$ copies of $C$ has the same local minimal polynomial $P-1$ as $C$, although its local characteristic polynomial is $(P-1)^b$. For $b>1$, requiring a squarefree Fitting generator would discard all of these local modules, including those for which $P-1\mid T^{q^{bn}}-T$.

\subsection{Further questions}

Proposition~\ref{prop:fixedrank} gives a negative answer to the two-degree completion question for general integral Drinfeld modules. In each rank $r\ge2$ it also shows that the universal moduli are precisely the squarefree composite divisors of $T^q-T$. Theorem~\ref{thm:descent} gives the family \eqref{eq:descent} obtained by descent, for which completion is possible.
For $C$ the lower bound $F_C(n)\ge q^n/n^{A_0}$ along a subsequence fails over $\F_2$, whereas Proposition~\ref{prop:pairs} establishes it with any $A_0>4$ in all sufficiently large even degrees when $p$ is odd and $q>685090p^2$. For the extension problem, Proposition~\ref{prop:residuedegrees} gives explicit criteria for linear primes and for irreducible polynomials of Artin--Schreier form $T^p-c^{p-1}T-b$. We ask the following questions.

\begin{enumerate}[(1)]
\item Which integral Drinfeld modules admit the two sets of primes of Theorem~\ref{thm:twodegree}(1)? When can one require both $\#\PP_s\ge q^s/s^C$ and a fixed bound on $\#D(P)$, as in (2)?
\item Does the asymptotic \eqref{eq:evenmain} hold for every $q>2$? What is the leading term in odd degrees with fixed least prime factor?
\item For which other primes $P$ can the condition $P^f-1\mid T^{q^{Dn}}-T$ of Proposition~\ref{prop:extension} be expressed in terms of orders and traces?
\end{enumerate}

\section*{AI declarations}

The initial draft was informed by the authors' study of \cite{BHS}. During the preparation and revision of this work, the authors used artificial intelligence tools for assistance with exposition and language. They also used artificial intelligence tools, together with Lean~4 and related mathematical tools, to assist with the mathematical review, including selected algebraic identities and independent small-degree computations. The authors reviewed and edited all tool-assisted output and take full responsibility for the content of this article.


\clearpage
\begin{thebibliography}{99}

\bibitem{AGP}
W. R. Alford, A. Granville and C. Pomerance, \emph{There are infinitely many Carmichael numbers}, Ann. of Math. (2) \textbf{139} (1994), no. 3, 703--722.
\url{https://doi.org/10.2307/2118576}.

\bibitem{Anderson}
G. W. Anderson, \emph{$t$-motives}, Duke Math. J. \textbf{53} (1986), no. 2, 457--502.
\url{https://doi.org/10.1215/S0012-7094-86-05328-7}.

\bibitem{BHS}
S. Bae, S. Hu and M. Sha, \emph{On the Carmichael rings, Carmichael ideals and Carmichael polynomials}, Colloq. Math. \textbf{171} (2023), no. 1, 1--17.
\url{https://doi.org/10.4064/cm8601-1-2022}.

\bibitem{Gorodetsky}
O. Gorodetsky, \emph{Mean values of arithmetic functions in short intervals and in arithmetic progressions in the large-degree limit}, Mathematika \textbf{66} (2020), no. 2, 373--394.
\url{https://doi.org/10.1112/mtk.12032}.

\bibitem{Hsu}
C.-N. Hsu, \emph{On Carmichael polynomials}, J. Number Theory \textbf{71} (1998), no. 2, 257--274.
\url{https://doi.org/10.1006/jnth.1998.2227}.

\bibitem{Lando}
G. Lando, \emph{Square-free values of polynomials evaluated at primes over a function field}, Q. J. Math. \textbf{66} (2015), no. 3, 905--924.
\url{https://doi.org/10.1093/qmath/hav023}.

\bibitem{Lucas}
A. Lucas, \emph{Carmichael polynomials for Drinfeld modules}, arXiv:2612.14986v1 [math.NT].
\url{https://arxiv.org/abs/2612.14986v1}.

\bibitem{MurtyScherk}
V. K. Murty and J. Scherk, \emph{Effective versions of the Chebotarev density theorem for function fields}, C. R. Acad. Sci. Paris S\'er. I Math. \textbf{319} (1994), no. 6, 523--528.
\url{https://doi.org/10.3406/cras.1994.59237}.

\bibitem{Poonen}
B. Poonen, \emph{Local height functions and the Mordell--Weil theorem for Drinfeld modules}, Compositio Math. \textbf{97} (1995), no. 3, 349--368.
\url{https://www.numdam.org/item/CM_1995__97_3_349_0/}.

\bibitem{Rosen}
M. Rosen, \emph{Number Theory in Function Fields}, Graduate Texts in Mathematics 210, Springer, New York, 2002.
\url{https://doi.org/10.1007/978-1-4757-6046-0}.

\bibitem{SawinShusterman}
W. Sawin and M. Shusterman, \emph{On the Chowla and twin primes conjectures over $\F_q[T]$}, Ann. of Math. (2) \textbf{196} (2022), no. 2, 457--506.
\url{https://doi.org/10.4007/annals.2022.196.2.1}.

\bibitem{Stichtenoth}
H. Stichtenoth, \emph{Algebraic Function Fields and Codes}, second ed., Graduate Texts in Mathematics 254, Springer, Berlin, 2009.
\url{https://doi.org/10.1007/978-3-540-76878-4}.

\end{thebibliography}
\end{document}